\documentclass[3p,times]{elsarticle}
\usepackage{graphicx}
\graphicspath{{./Figures/}}
\usepackage{sidecap}
\usepackage{amssymb,amsmath,amsthm,amsbsy}
\usepackage{calligra,calrsfs,mathrsfs}
\usepackage{multirow}
\usepackage[normalem]{ulem}\usepackage{cancel}
\usepackage[usenames,dvipsnames]{color}
\usepackage{copyrightbox}
\usepackage{cases}
\usepackage{pgfplots}
\usepackage{subcaption}
\usepackage{tikz} 
\usepackage{tkz-euclide}
\usepackage{tikz-dimline}
\usetikzlibrary[patterns]
\usepackage{hyperref}
\usepackage[ruled,vlined]{algorithm2e}
\usepackage{algpseudocode}
\usepackage{dsfont}
\usepackage{caption}
\usepackage{epstopdf}
\usepackage{epsfig}
\usepackage{natbib}
\usepackage{grffile}
\usepackage{comment}
\usepackage{enumerate}
\usepackage{booktabs}
\usepackage{accents}
\usepackage{colortbl}
\usepackage{todonotes}
\usepackage{array}
\newcolumntype{P}[1]{>{\centering\arraybackslash}p{#1}}
\usepackage{float}
\usepackage[T1]{fontenc}
\usepackage[latin9]{inputenc}
\usepackage{geometry}
\usepgfplotslibrary{fillbetween}
\usetikzlibrary{patterns}
\usepackage{color}
\usepackage{stmaryrd}
\usepackage{setspace}
\usepackage{amsthm}
\usepackage{textcomp}
\usepackage[bottom]{footmisc}
\usepackage{hyperref}
\usepackage{soul,xcolor}
\usepackage[inline]{enumitem}
\usepackage{textcomp}
\usepackage{adjustbox}
\DeclareMathAlphabet{\mathcal}{OMS}{cmsy}{m}{n}

\newcommand{\ifcomment}{\iffalse}

\newcommand{\bs}[1]{\boldsymbol{#1}}

\newdefinition{rem}{Remark}

\biboptions{sort&compress}

\begin{document}

\begin{frontmatter}
	
\title{Preconditioning Hyperelasticity and Elastoplasticity in Porous Microstructures}
	
\author[psu]{Kangan Li}
\author[psu]{Tahmid Rakin Siddiqui}
\author[psu]{Yashar Mehmani\corref{ca}}
\ead{yzm5192@psu.edu}
\address[psu]{Energy and Mineral Engineering Department, The Pennsylvania State University, University Park, Pennsylvania 16802, USA}
\cortext[ca]{Corresponding author}
	
	\begin{abstract}
		Image-based simulations of large deformations and plastic yielding in porous materials, such as subsurface rocks and trabecular bone, solve a linear system at each Newton iteration of every load step. Two-level preconditioners, which combine a coarse space with a smoother, accelerate the iterative solution of these systems. However, the coarse space can be expensive to build and can degrade if reused as the tangent stiffness matrix evolves during loading. Here, we extend the high-order pore-level multiscale method (hPLMM), a two-level preconditioner developed for linear elasticity, to finite-strain hyperelasticity and small-strain elastoplasticity in 2D and 3D microstructures. We benchmark hPLMM against algebraic multigrid and two-level Schwarz preconditioners, the best of which take 1.5 to 4.7 times as long on average. Interestingly, the preferred update strategy differs for the two problems. In hyperelasticity, large deformations can alter the stiffness in all directions, so rebuilding the coarse space at every load step becomes necessary. In elastoplasticity, yielding lowers the stiffness primarily along the plastic flow direction, so a coarse space built at zero load can remain effective at later loads. We attribute the efficacy of hPLMM to its mortar nodes and domain decomposition, which splits the solid at geometric constrictions, where deformation concentrates.
	\end{abstract}
	
\end{frontmatter}

\section{Introduction} \label{sec:intro}

A mechanistic understanding of large deformations and plastic yielding in porous materials is key to several subsurface, manufacturing, and medical applications. In underground CO$_2$ and hydrogen storage, injecting fluids stresses the reservoir rock and the cap rock that seals it, and the repeated injection and withdrawal of hydrogen can deform the rock plastically~\cite{krevor2023subsurface}. Among manufactured porous media, elastomeric foams deform elastically to large strains, whereas metal foams absorb impact energy by collapsing plastically~\cite{gibson1997cellular}. The latter are therefore sought after as lightweight armor~\cite{marx2020armor} and aircraft components~\cite{marx2020airplane}. In medicine, the yielding and failure of trabecular bone contribute to osteoporotic fractures~\cite{keaveny2001biomechanics}. Pore-scale models provide fundamental understanding by linking the microstructure of a porous sample to its macroscopic mechanical response~\cite{andra2013digital}. The microstructure is often captured by an X-ray $\mu$CT image~\cite{wildenschild2013x}, on which the equations governing the deformation of the solid are discretized and solved.

The grid used for this discretization, which we call the \textit{fine grid}, typically conforms to the voxels of the image~\cite{arns2002fem}. Since the fine grid must resolve the microstructure of a statistically representative volume, the discretized equations often involve millions of unknowns. For problems involving large deformation and plastic yielding, these equations are nonlinear and solved with Newton's method, which linearizes them at every iteration. The resulting linear systems are large and sparse, rendering their solution the main computational bottleneck. This in turn demands iterative solvers, among which Krylov subspace methods such as GMRES are widely used~\cite{saad2003book}. However, the geometric complexity of the pore space, the small grid size needed to resolve details, and the material nonlinearity make these systems severely ill-conditioned. Iterative solvers thus require robust and efficient preconditioning for rapid convergence~\cite{wathen2015precond}.

Algebraic multigrid (AMG) is a popular preconditioner for the linearized system $\hat{\mathrm{A}}\hat{x}\!=\!\hat{b}$, where $\hat{\mathrm{A}}$ is the tangent stiffness matrix. AMG applies a two-level scheme recursively, in which a smoother damps high-frequency errors and a coarse correction removes low-frequency errors within a coarse space spanned by the columns of a prolongation matrix $\hat{\mathrm{P}}$. For elasticity, AMG constructs this coarse space in two ways. The first uses a block-diagonal prolongation, $\hat{\mathrm{P}}\!=\!\mathrm{diag}(\hat{\mathrm{P}}_x,\hat{\mathrm{P}}_y,\hat{\mathrm{P}}_z)$, with one block per displacement component, while the coarse matrix $\hat{\mathrm{P}}^\top\hat{\mathrm{A}}\hat{\mathrm{P}}$ retains the coupling between components through the full $\hat{\mathrm{A}}$~\cite{ruge1987algebraic}. A simpler variant trades this coupling for sparsity by applying scalar AMG to the block-diagonal part of $\hat{\mathrm{A}}$ alone~\cite{white2019twostage}. Such component-wise treatment degrades as the material approaches incompressibility~\cite{axelsson1978iterative}, a weakness that block preconditioners for mixed formulations avoid by approximating the pressure Schur complement~\cite{liu2019robust}. The second, smoothed aggregation, builds the coarse space from rigid-body modes restricted to small groups of nodes~\cite{vanek1996algebraic}. In finite element analyses of bone microstructures, aggregation-based AMG has solved finite-strain~\cite{adams2004ultrascalable} and linear elasticity problems with over a billion unknowns~\cite{arbenz2008scalable}. Geometric multigrid on unstructured meshes has also been applied to large-deformation elasticity and plasticity~\cite{adams2000parallel}.

Domain decomposition methods offer a competing approach where coarse spaces are constructed by solving local problems on subdomains, as in FETI-DP~\cite{farhat2001feti} and the generalized Dryja-Smith-Widlund (GDSW) preconditioner~\cite{dohrmann2008domain}. GDSW, a two-level overlapping Schwarz technique, has also been extended to nearly incompressible elasticity~\cite{dohrmann2009overlapping}.
The FETI-DP and GDSW coarse spaces tend to degrade when large jumps in material properties cross the subdomain interfaces.
Adaptive variants restore robustness by enriching the coarse space with eigenvectors computed on the subdomains~\cite{spillane2014abstract} or interfaces~\cite{heinlein2019adaptive}. Such enrichments have also been deployed for FETI-DP when plastic zones intersect subdomain interfaces~\cite{klawonn2016newton}. Two-level Schwarz methods have been further extended to thermo-elastoplasticity~\cite{bevilacqua2026highly}, as well as to preconditioning of the nonlinear equations themselves to accelerate Newton convergence~\cite{ho2026two}. A major remaining gap is that none of these preconditioners adapts to the specific microstructure when constructing the coarse space. Recent work has suggested that solver performance improves when the decomposition places subdomain interfaces at geometric constrictions of the solid, where the deformation tends to concentrate~\cite{khan2025hPLMM}.

The pore-level multiscale method (PLMM) obtains such a decomposition by applying a watershed segmentation from image analysis~\cite{beucher1979water} to the binary image of the solid~\cite{mehmani2021multiscale}. The segmentation splits the solid into non-overlapping subdomains, or \textit{grain grids}, that meet at \textit{contact interfaces} located at the constrictions. PLMM was first developed as an approximate multiscale solver for pore-scale flow~\cite{mehmani2018mult} and later extended to the frictional contact~\cite{mehmani2021multiscale}, elastic deformation~\cite{li2023multiscale}, and fracture~\cite{khan2023order} of porous solids. The algebraic formulation of PLMM as a preconditioner has since been developed for the deformation of porous media with static~\cite{mehmani2023multiscale} and evolving~\cite{li2023smooth} fractures, and for Stokes~\cite{mehmani2025multiscale} and Navier-Stokes~\cite{li2025preconditioning} flow. In this form, PLMM combines a coarse preconditioner $\mathrm{M_G}$, built from local problems solved on the grain grids, with a local smoother $\mathrm{M_L}$. The coarse preconditioner attenuates low-frequency errors, and the remaining errors concentrate near the interfaces. The smoother removes these high-frequency errors by acting on thin overlapping regions around each interface and on the grain grids~\cite{li2023smooth}. A high-order variant, hPLMM, further enriches the coarse space with multiple mortar nodes per interface and reduces to PLMM with one node~\cite{khan2024high, khan2025hPLMM}.

In this work, we extend the hPLMM preconditioner to finite-strain hyperelasticity and small-strain elastoplasticity in porous microstructures. In both regimes, the tangent stiffness matrix changes across Newton iterations and load steps, so a coarse preconditioner built from an earlier matrix can degrade. Newton-Krylov methods nevertheless commonly reuse such preconditioners to avoid the cost of rebuilding them~\cite{knoll2004jacobian}. Khan and Mehmani~\cite{khan2025hPLMM} suggested that reusing the initial $\mathrm{M_G}$ is worthwhile in plasticity and finite-strain mechanics, provided the matrix changes locally or mildly, but did not test such reuse. We therefore compare two update strategies herein: $\mathrm{hPLMM_L}$ (L for linear), which retains the linear-elastic $\mathrm{M_G}$ built at zero load throughout the run, and $\mathrm{hPLMM_N}$ (N for nonlinear), which rebuilds $\mathrm{M_G}$ at every load step. We benchmark the corresponding wall-clock times against smoothed-aggregation AMG (SA-AMG), component-wise AMG (cAMG), and GDSW preconditioners on four 2D and 3D porous microstructures. We also propose a criterion, measurable at runtime, that decides when to rebuild $\mathrm{M_G}$ in $\mathrm{hPLMM_L}$, and examine how the number of mortar nodes per interface and the domain decomposition affect the performance of $\mathrm{hPLMM_L}$.

We find that hPLMM beats or ties AMG and GDSW on all four domains in both problems. On average, the best GDSW and AMG variants take 1.6 and 4.7 times as long in nearly incompressible hyperelasticity, and 1.5 and 2.0 in elastoplasticity. Interestingly, rebuilding $\mathrm{M_G}$ at every load step pays off in hyperelasticity, while in elastoplasticity, the $\mathrm{M_G}$ and $\mathrm{M_L}$ built at zero load remain effective. This is because large deformations of a nearly incompressible solid change the stiffness in all directions, whereas yielding lowers it mainly along the plastic flow direction. We attribute the efficacy of hPLMM primarily to its domain decomposition, which places the contact interfaces at geometric constrictions, where deformation concentrates. The smoother then removes the errors that $\mathrm{M_G}$ leaves behind.

The paper is organized as follows: Section~\ref{sec:problem} describes the governing equations of finite-strain hyperelasticity and small-strain elastoplasticity, along with their discretization and linearization. Section~\ref{sec:multi_precon} reviews the hPLMM preconditioner and defines the $\mathrm{hPLMM_L}$ and $\mathrm{hPLMM_N}$ strategies. In Section~\ref{sec:prob_set}, we detail the porous microstructures, benchmark preconditioners, and loading conditions. Section~\ref{sec:results} presents our results, and Section~\ref{sec:discussion} discusses a criterion for rebuilding $\mathrm{M_G}$, mortar nodes and decomposition, and future extensions. Section~\ref{sec:conclusion} concludes the paper.
\section{Problem description} \label{sec:problem}

Consider the quasi-static deformation of a porous solid in two nonlinear regimes: (1) finite-strain hyperelasticity; and (2) small-strain elastoplasticity. Below, we present the governing equations of each, followed by their discretization and linearization. In both regimes, the geometric irregularity of the pore space and the material nonlinearity yield ill-conditioned linear systems at every Newton iteration, which require preconditioning for Krylov solvers to converge rapidly. Throughout, bold letters denote vectors and second-order tensors, blackboard-bold letters fourth-order tensors, and italic letters scalars. All 2D problems in this work are posed in plane strain.

\begin{figure}[t!]
    \centering
	\includegraphics[width=\linewidth]{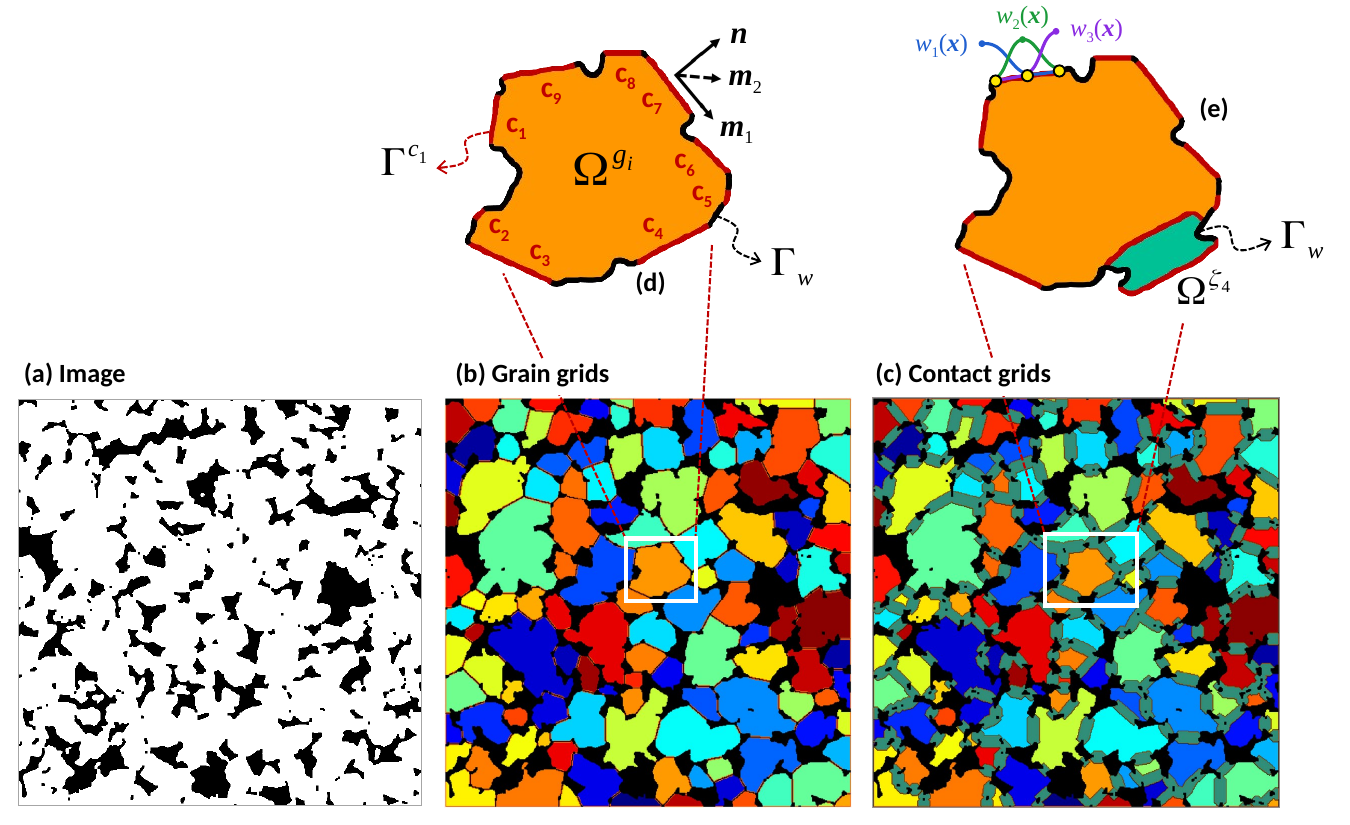}
	\caption{Schematic of a pore-scale image and its decomposition into grain grids and contact grids. (a) The image consists of a solid phase $\Omega$ (white) and void space (black). (b) The solid phase $\Omega$ is decomposed into grain grids $\Omega^{g_i}$ (randomly colored). (c) Contact grids $\Omega^{\zeta_k}$ (teal) cover the interfaces, $\Gamma^{c_j}$, between grain grids. (d) The boundary $\partial\Omega^{g_i}$ consists of pore walls $\Gamma_w$ (black) and interfaces $\Gamma^{c_j}$ with neighboring grain grids (red). The unit normal, $\bs{n}$, and unit tangents, $\{\bs{m}_1,\bs{m}_2\}$, are also depicted. (e) A detailed view of a contact grid $\Omega^{\zeta_k}$ (teal) covering the interface $\Gamma^{c_k}$. Also shown are the mortar functions, $w_m(\bs{x})$, of three mortar nodes (yellow) on one interface. The functions are taken to be Gaussians.}
	\label{fig:main_sketch}
\end{figure}

\subsection{Hyperelasticity} \label{subsec:hyperelasticity}

Consider a porous solid whose reference configuration is $\Omega_0\!\subset\!\mathbb{R}^D$ (Fig.~\ref{fig:main_sketch}a), where $D$ is the number of spatial dimensions. Such domains are typically obtained from X-ray $\mu$CT imaging~\cite{wildenschild2013x, cnudde2013x}. We formulate the problem in the reference (Lagrangian) configuration. A nonlinear mapping, $\bs{\varphi}\!:\!\Omega_0\!\rightarrow\!\Omega$, takes each material point $\bs{X}\!\in\!\Omega_0$ to its position $\bs{x}\!=\!\bs{\varphi}(\bs{X})$ in the current configuration, $\Omega$. The displacement field is $\bs{u}(\bs{X})\!=\!\bs{x}-\bs{X}$, and the deformation gradient is $\bs{F}\!=\!\nabla_X\bs{\varphi}\!=\!\bs{I}+\nabla_X\bs{u}$, where $\nabla_X$ is the gradient with respect to $\bs{X}$ and $\bs{I}$ is the second-order identity tensor. Physical admissibility requires $J\!=\!\det(\bs{F})\!>\!0$, which precludes material interpenetration. The right Cauchy-Green deformation tensor, a strain measure for frame-invariant constitutive modeling, is defined as $\bs{C}\!=\!\bs{F}^\top\bs{F}$.

The equilibrium of the solid is governed by the momentum balance in the reference configuration:
\begin{equation} \label{eq:govern_hyper}
	-\nabla_X \cdot \bs{P} = \bs{b} \; , \quad \mbox{in } \Omega_0
\end{equation}
where $\bs{P}$ is the first Piola-Kirchhoff stress tensor and $\bs{b}$ the body force per unit reference volume. The boundary $\Gamma_0\!=\!\partial\Omega_0$ is partitioned into non-overlapping Dirichlet and Neumann regions, $\Gamma_{0,D}$ and $\Gamma_{0,N}$, on which we impose:
\begin{subequations} \label{eq:hyper_bcs}
	\begin{align}
		\bs{u} &= \bs{u}_D(\bs{X}) \; , \quad \text{on } \Gamma_{0,D} \\
		\bs{P} \bs{N} &= \bs{T}_N(\bs{X}) \; , \quad \text{on } \Gamma_{0,N}
	\end{align}
\end{subequations}
where $\bs{u}_D$ is the prescribed displacement, $\bs{T}_N$ the prescribed nominal traction, and $\bs{N}$ the outward unit normal on $\Gamma_0$. The pore walls, $\Gamma_{0,w}\!\subset\!\Gamma_{0,N}$, are traction-free ($\bs{T}_N\!=\!\bs{0}$), which corresponds to zero pore pressure.

We consider isotropic, rubber-like materials described by the Mooney-Rivlin model. The strain-energy density per unit reference volume, $\varPsi$, splits additively into an isochoric part, $W$, and a volumetric part, $U$:
\begin{equation} \label{eq:helmholtz_split}
	\varPsi(\bs{F}) = W(\bar{I}_1, \bar{I}_2) + U(J) = C_1 (\bar{I}_1 - 3) + C_2 (\bar{I}_2 - 3) + \frac{\kappa}{2}(J-1)^2
\end{equation}
Here, $C_1$ and $C_2$ are material constants that set the initial shear modulus, $\mu\!=\!2(C_1+C_2)$. The initial bulk modulus, $\kappa$, penalizes volume change. The modified (isochoric) invariants $\bar{I}_1$ and $\bar{I}_2$ read:
\begin{subequations} \label{eq:mod_invariants}
	\begin{align}
		\bar{I}_1 &= J^{-2/3} I_1 = J^{-2/3} \, \mathrm{tr}(\bs{C}) \\
		\bar{I}_2 &= J^{-4/3} I_2 = \frac{1}{2} J^{-4/3} \left[ (\mathrm{tr}(\bs{C}))^2 - \mathrm{tr}(\bs{C}^2) \right]
	\end{align}
\end{subequations}
where $I_1$ and $I_2$ are the first and second principal invariants of $\bs{C}$, respectively.

The first Piola-Kirchhoff stress is work-conjugate to $\bs{F}$, and it follows from $\varPsi$ as:
\begin{equation} \label{eq:pk1_def}
	\bs{P} = \frac{\partial \varPsi}{\partial \bs{F}} = \frac{\partial W}{\partial \bs{F}} + \frac{\partial U}{\partial \bs{F}}
\end{equation}
Substituting Eq.~\ref{eq:pk1_def} into Eq.~\ref{eq:govern_hyper} yields a nonlinear equation for $\bs{u}$, whose discretization we describe in Section~\ref{subsec:discretization}.

\subsection{Elastoplasticity} \label{subsec:elastoplasticity}

In the small-strain regime, we use rate-independent, associative elastoplasticity to model materials that flow irreversibly once the stress reaches a yield threshold. Since deformations are infinitesimal, the current and reference configurations coincide, and the momentum balance in terms of the Cauchy stress tensor, $\bs{\sigma}$, reads:
\begin{equation}\label{eq:govern_plastic}
	- \nabla \cdot \bs{\sigma} = \bs{b} \; , \quad \text{in } \Omega
\end{equation}
where $\bs{b}$ is the body force. The boundary conditions are the small-strain counterparts of Eq.~\ref{eq:hyper_bcs}, namely, $\bs{u}\!=\!\bs{u}_D$ on the Dirichlet region, $\Gamma_D$, and $\bs{\sigma}\bs{n}\!=\!\bs{t}_N$ on the Neumann region, $\Gamma_N$, of $\Gamma\!=\!\partial\Omega$. Here, $\bs{t}_N$ is the prescribed traction and $\bs{n}$ the outward unit normal. As in Section~\ref{subsec:hyperelasticity}, the pore walls are traction-free.

The total strain, $\bs{\varepsilon}\!=\!\frac{1}{2}(\nabla\bs{u}+\nabla^\top\bs{u})$, splits additively into an elastic part, $\bs{\varepsilon}^e$, and an irreversible plastic part, $\bs{\varepsilon}^p$:
\begin{equation}
	\bs{\varepsilon} = \bs{\varepsilon}^e + \bs{\varepsilon}^p 
\end{equation}
The Cauchy stress follows from the elastic strain through Hooke's law:
\begin{equation}
	\bs{\sigma} = \mathbb{C} : \bs{\varepsilon}^e = \mathbb{C} : (\bs{\varepsilon} - \bs{\varepsilon}^p)
\end{equation}
where $\mathbb{C}$ is the fourth-order isotropic elasticity tensor, whose components read:
\begin{equation}
	\mathbb{C}_{ijkl} = \lambda \delta_{ij} \delta_{kl} + \mu (\delta_{ik} \delta_{jl} + \delta_{il} \delta_{jk})
\end{equation}
where $\lambda$ and $\mu$ are the Lam\'{e} parameters, and $\delta_{ij}$ is the Kronecker delta.

The onset of plastic yielding is governed by a yield function, $f(\bs{\sigma},\alpha)$, where $\alpha$ is the equivalent plastic strain that tracks the deformation history.
We adopt $J_2$ (von Mises) plasticity with linear isotropic hardening:
\begin{equation}
	f(\bs{\sigma}, \alpha) = \| \bs{s} \| - \sqrt{\frac{2}{3}} \left( \sigma_Y + H\alpha \right) 
\end{equation}
where $\bs{s}\!=\!\bs{\sigma}-\frac{1}{3}\mathrm{tr}(\bs{\sigma})\bs{I}$ is the deviatoric stress, $\sigma_Y$ the initial yield stress, and $H$ ($\geq\!0$ herein) the hardening modulus. The plastic strain and the equivalent plastic strain evolve by the associative flow rule:
\begin{equation}
	\dot{\bs{\varepsilon}}^p = \dot{\gamma} \frac{\partial f}{\partial \bs{\sigma}} = \dot{\gamma} \frac{\bs{s}}{\|\bs{s}\|} \; , \quad \dot{\alpha} = \sqrt{\frac{2}{3}} \dot{\gamma} 
\end{equation}
where $\dot{\gamma}$ is the plastic multiplier, subject to the Karush-Kuhn-Tucker (KKT) conditions:
\begin{equation}
	\dot{\gamma} \geq 0 \; , \quad f(\bs{\sigma}, \alpha) \leq 0 \; , \quad \dot{\gamma} f(\bs{\sigma}, \alpha) = 0
\end{equation}

We integrate the constitutive equations with the standard radial return mapping~\cite{neto2011PlasticFiniteStrain}. To advance from load step $n$ to $n\!+\!1$, we first compute the elastic trial stress, $\bs{\sigma}^{trial}_{n+1}\!=\!\mathbb{C}:(\bs{\varepsilon}_{n+1}-\bs{\varepsilon}^p_n)$.
If $f(\bs{\sigma}^{trial}_{n+1},\alpha_n)\!>\!0$, the stress is projected back onto the updated yield surface. For linear hardening, this projection has the closed form:
\begin{equation}
	\bs{\sigma}_{n+1} = \bs{\sigma}^{trial}_{n+1} - 2 \mu \Delta \gamma \frac{\bs{s}^{trial}_{n+1}}{\|\bs{s}^{trial}_{n+1}\|} \; , \quad \text{where} \quad \Delta \gamma = \frac{f^{trial}_{n+1}}{2 \mu + \frac{2}{3} H} 
\end{equation}
with $f^{trial}_{n+1}\!=\!f(\bs{\sigma}^{trial}_{n+1},\alpha_n)$ and $\alpha_{n+1}\!=\!\alpha_n+\sqrt{2/3}\,\Delta\gamma$.
Differentiating this update with respect to $\bs{\varepsilon}_{n+1}$ gives the consistent tangent modulus~\cite{neto2011PlasticFiniteStrain}, which Newton's method uses to solve the nonlinear Eq.~\ref{eq:govern_plastic} (Section~\ref{subsec:discretization}).

\subsection{Discretization and linearization} \label{subsec:discretization}

We discretize the governing equations, Eq.~\ref{eq:govern_hyper} for hyperelasticity and Eq.~\ref{eq:govern_plastic} for elastoplasticity, with the FEM on a Cartesian grid, henceforth referred to as the \textit{fine grid}. This grid conforms to the pixels of the pore-scale image (Fig.~\ref{fig:main_sketch}a), and its element size is an integer fraction of the pixel size. However, the preconditioners presented in Section~\ref{sec:multi_precon} are algebraic and apply equally to unstructured grids and other spatial discretizations (e.g., finite volumes).

The discrete equations are nonlinear in the nodal displacements, since $\bs{P}$ derives from the Mooney-Rivlin energy (Eq.~\ref{eq:pk1_def}) and $\bs{\sigma}$ from the $J_2$ flow rule (Section~\ref{subsec:elastoplasticity}). We apply the load in increments and, at every load step, solve these equations with Newton's method. Each Newton iteration requires the solution of a linear system:
\begin{equation} \label{eq:ls_all}
	\hat{\mathrm{A}}\hat{x} = \hat{b}
\end{equation}
where $\hat{\mathrm{A}}$ is the tangent stiffness matrix, $\hat{b}$ the residual force vector, and $\hat{x}$ the displacement update.

The system in Eq.~\ref{eq:ls_all} is large, sparse, and ill-conditioned. The geometry contributes to ill-conditioning in two ways. First, the fine grid must resolve the smallest features of the microstructure, and the condition number of $\hat{\mathrm{A}}$ grows as the inverse square of the element size. Second, narrow grain contacts introduce soft modes, in which most of the deformation localizes at these contacts. The material response also contributes. In hyperelasticity, near-incompressibility ($\kappa\!\gg\!\mu$) makes volumetric modes far stiffer than deviatoric ones. In elastoplasticity, yielding lowers the tangent stiffness along the flow direction from $2\mu$ to $2\mu H/(3\mu+H)$, which vanishes for perfect plasticity ($H\!=\!0$). For statistically representative domains, especially in 3D, solving Eq.~\ref{eq:ls_all} with a direct solver becomes prohibitive. This calls for Krylov subspace solvers, such as GMRES, whose rapid convergence relies on robust preconditioning.

\section{Pore-level multiscale preconditioner} \label{sec:multi_precon}

We briefly review the hPLMM preconditioner, originally developed for linear elasticity~\cite{khan2025hPLMM}, and apply it to Eq.~\ref{eq:ls_all}, the linear system that Newton's method yields for both hyperelasticity and elastoplasticity. The preconditioner, $\mathrm{M}$, combines a coarse (or global) preconditioner, $\mathrm{M_G}$, with a fine-grid (or local) smoother, $\mathrm{M_L}$. Section~\ref{sec:precon_structure} describes how the two are combined, and Section~\ref{sec:domain_decomp} presents the domain decomposition on which both rest. Sections~\ref{sec:global_precon} and~\ref{sec:local_smoother} review the construction of $\mathrm{M_G}$ and $\mathrm{M_L}$, respectively. Section~\ref{sec:nonlinear_strategy} presents the two strategies compared in this work: (1) building $\mathrm{M_G}$ once from the linear-elastic stiffness; and (2) rebuilding it at every load step.

\subsection{Overall structure} \label{sec:precon_structure}

The hPLMM preconditioner is a multiplicative combination of $\mathrm{M_G}$ and $\mathrm{M_L}$:
\begin{equation} \label{eq:multi_precond}
	\mathrm{M}^{-1} = \mathrm{M}_\mathrm{G}^{-1} + \mathrm{M}_\mathrm{L}^{-1}(\mathrm{I} - \hat{\mathrm{A}} \mathrm{M}_\mathrm{G}^{-1})
\end{equation}
where $\mathrm{M_G}$ first attenuates the low-frequency errors and $\mathrm{M_L}$ then removes the high-frequency errors that remain, so that together they cover the entire error spectrum.
The smoother may apply a base smoother in several multiplicative stages~\cite{li2023smooth}, but we use a single stage herein. To be effective, the smoother must be compatible with $\mathrm{M_G}$, that is, it must remove the error modes that $\mathrm{M_G}$ leaves behind. Black-box smoothers, such as Gauss-Seidel or incomplete LU factorization, lack this compatibility because they account for neither the physics nor the geometric complexity of the pore space. As a result, they converge slowly or stagnate~\cite{mehmani2023multiscale, li2023smooth}. We therefore adopt the contact-grain smoother~\cite{li2023smooth}, which uses the same domain decomposition as $\mathrm{M_G}$ (Section~\ref{sec:domain_decomp}) and is reviewed in Section~\ref{sec:local_smoother}.
Because $\mathrm{M_G}$ and $\mathrm{M_L}$ act in sequence without a reverse sweep, $\mathrm{M}$ is nonsymmetric. Hence, we solve Eq.~\ref{eq:ls_all} with GMRES~\cite{saad2003book}.

\subsection{Domain decomposition} \label{sec:domain_decomp}

Central to the construction of both $\mathrm{M_G}$ and $\mathrm{M_L}$ is a decomposition of the domain at its geometric constrictions. In hyperelasticity, we decompose the reference configuration, $\Omega_0$, which coincides with $\Omega$ in elastoplasticity, and drop the subscript 0 hereafter.
The decomposition yields $N^g$ non-overlapping \textit{grain grids}, $\Omega^{g_i}$, that represent local enlargements of the solid. Each pair of neighboring grain grids shares one or more \textit{contact interfaces}, $\Gamma^{c_j}$, located at local constrictions, and we denote the total number of interfaces by $N^c$. We obtain this decomposition by applying a modified watershed segmentation to the binary pore-scale image (Fig.~\ref{fig:main_sketch}a)~\cite{mehmani2021multiscale}. Fig.~\ref{fig:main_sketch}b shows the result, with grain grids as randomly colored regions, and Fig.~\ref{fig:main_sketch}d highlights the contact interfaces of one grain grid in red. An oversized grain grid can be decomposed further by applying the watershed recursively, balancing the cost of the local solves.

Since high-frequency errors concentrate near $\Gamma^{c_j}$ after the application of $\mathrm{M_G}$, we also define $N^\zeta$ overlapping subdomains, $\Omega^{\zeta_k}$, and call them \textit{contact grids}. Each contact grid covers a contact interface and a thin region around it (Figs.~\ref{fig:main_sketch}c and~\ref{fig:main_sketch}e). Its width is user-defined and set to 12 pixels (6 per side) in 2D and 4 (2 per side) in 3D.
Similar to~\cite{li2023smooth}, and unlike in the original PLMM~\cite{mehmani2021multiscale, li2023multiscale}, we do not merge overlapping contact grids.
Hence, $N^\zeta\!=\!N^c$, and each contact grid yields a small local system. The union of all contact grids covers only a small fraction of $\Omega$.

\subsection{Coarse preconditioner} \label{sec:global_precon}

The coarse preconditioner approximates the solution of Eq.~\ref{eq:ls_all} by a Galerkin projection onto a small coarse space, spanned by the columns of an effective prolongation matrix, $\hat{\mathrm{P}}$. It reads:
\begin{equation} \label{eq:mg_struct}
	\mathrm{M}_\mathrm{G}^{-1} = \hat{\mathrm{P}}\, (\mathrm{A^o})^{-1}\, \hat{\mathrm{P}}^\top
	\qquad
	\mathrm{A^o} = \hat{\mathrm{P}}^\top \hat{\mathrm{A}}\, \hat{\mathrm{P}}
\end{equation}
where $\mathrm{A^o}$ is the coarse matrix. Reading Eq.~\ref{eq:mg_struct} from right to left, $\mathrm{M_G^{-1}}$ restricts a fine-grid vector to the coarse space with $\hat{\mathrm{P}}^\top$, solves the coarse system there, and interpolates the result back to the fine grid with $\hat{\mathrm{P}}$. We build $\hat{\mathrm{P}}\!=\!\mathrm{W}\mathrm{Q}\mathrm{P}$ from a permutation ($\mathrm{W}$), a reduction ($\mathrm{Q}$), and a prolongation ($\mathrm{P}$) matrix. All are sparse and described below.
\\

\noindent \textbf{Permutation ($\mathrm{W}$).} The permutation matrix, $\mathrm{W}$, reorders the unknowns so that those interior to the grain grids come first, grouped by grain grid, followed by those on the contact interfaces, grouped by interface. Applying it to Eq.~\ref{eq:ls_all} yields $\mathrm{A}x\!=\!b$, partitioned into grain-interior ($g$) and contact-interface ($c$) blocks:
\begin{equation} \label{eq:permute}
	\mathrm{A} = \mathrm{W}^\top \hat{\mathrm{A}} \mathrm{W} =
	\begin{bmatrix}
		\mathrm{A}^g_g & \mathrm{A}^g_c \\
		\mathrm{A}^c_g & \mathrm{A}^c_c
	\end{bmatrix}
	\qquad
	x = \mathrm{W}^\top \hat{x} =
	\begin{bmatrix}
		x^g \\
		x^c
	\end{bmatrix}
	\qquad
	b = \mathrm{W}^\top \hat{b} =
	\begin{bmatrix}
		b^g \\
		b^c
	\end{bmatrix}
\end{equation}
Because the interfaces separate the grain grids and the FEM stencil is local, $\mathrm{A}^g_g$ is block diagonal, with one block, $\mathrm{A}^{g_i}_{g_i}$, per grain grid.
Each block is the stiffness matrix of $\Omega^{g_i}$ with its interfaces clamped (i.e., zero displacement). Moreover, $\mathrm{A}^c_g\!=\!(\mathrm{A}^g_c)^\top$, because the consistent tangents of hyperelasticity and associative plasticity are symmetric.
\\

\noindent \textbf{Reduction ($\mathrm{Q}$).} The reduction matrix, $\mathrm{Q}$, embeds the localization assumption of hPLMM~\cite{khan2024high}, namely that the displacement update along each contact interface is interpolated from $n_{mor}$ \textit{mortar nodes} on it. The matrix reads:
\begin{equation} \label{eq:reduced_defs}
	\mathrm{Q} =
	\begin{bmatrix}
		\mathrm{I} & \mathrm{O} \\
		\mathrm{O} & \mathrm{Q^o}
	\end{bmatrix}
	\qquad
	\mathrm{Q^o} =
	\begin{bmatrix}
		\mathrm{Q}^{c_1} & & \mathrm{O} \\
		& \ddots & \\
		\mathrm{O} & & \mathrm{Q}^{c_{N^c}}
	\end{bmatrix}
\end{equation}
where $\mathrm{Q}^{c_j}$ is a vertical stack of blocks $[w_1\mathrm{I}_D\;\cdots\;w_{n_{mor}}\mathrm{I}_D]$, one per fine-grid node on $\Gamma^{c_j}$. Here, $\mathrm{I}_D$ is the $D\!\times\!D$ identity matrix, $D$ is the spatial dimension, and $w_m$ is the value at that node of the \textit{mortar function} of the $m$-th mortar node. The mortar functions are Gaussians centered at the mortar nodes and normalized to sum to one at every fine-grid node~\cite{khan2024high} (spread parameter $\beta\!=\!4$). The mortar nodes are positioned on each interface by treating them as like-charged particles in equilibrium~\cite{khan2024high}. Thus, $\mathrm{Q^o}$ maps the $Dn_{mor}$ unknowns of each interface to all of its fine-grid nodes. For $n_{mor}\!=\!1$, each interface translates rigidly and hPLMM reduces to PLMM~\cite{mehmani2023multiscale, li2023smooth}. Substituting $x\!\approx\!\mathrm{Q}x_\mathrm{M}$ into $\mathrm{A}x\!=\!b$ and premultiplying by $\mathrm{Q}^\top$ yields the reduced system $\mathrm{A_M}x_\mathrm{M}\!=\!b_\mathrm{M}$, whose matrix and right-hand-side vector read:
\begin{equation} \label{eq:redu_orig}
	\mathrm{A_M} = \mathrm{Q}^\top \mathrm{A} \mathrm{Q} =
	\begin{bmatrix}
		\mathrm{A}^g_g & \bar{\mathrm{A}}^g_c \\
		\bar{\mathrm{A}}^c_g & \bar{\mathrm{A}}^c_c
	\end{bmatrix}
	\qquad
	b_\mathrm{M} = \mathrm{Q}^\top b =
	\begin{bmatrix}
		b^g \\
		\bar{b}^c
	\end{bmatrix}
\end{equation}
Here, $\bar{\mathrm{A}}^g_c\!=\!\mathrm{A}^g_c \mathrm{Q^o}$, $\bar{\mathrm{A}}^c_g\!=\!(\mathrm{Q^o})^\top \mathrm{A}^c_g\!=\!(\bar{\mathrm{A}}^g_c)^\top$, $\bar{\mathrm{A}}^c_c\!=\!(\mathrm{Q^o})^\top \mathrm{A}^c_c \mathrm{Q^o}$, and $\bar{b}^c\!=\!(\mathrm{Q^o})^\top b^c$. Physically, $\mathrm{Q^o}$ interpolates interface displacements from mortar nodes, and $(\mathrm{Q^o})^\top$ balances the forces integrated against each mortar function.
\\

\noindent \textbf{Prolongation ($\mathrm{P}$).} The prolongation matrix condenses $\mathrm{A_M}$ onto $Dn_{mor}$ unknowns per interface and one per grain grid:
\begin{equation} \label{eq:bc_matrix}
	\mathrm{P} =
	\begin{bmatrix}
		\mathrm{B} & \mathrm{C} \\
		\mathrm{I} & \mathrm{O}
	\end{bmatrix}
	\qquad
	\mathrm{B} = -(\mathrm{A}^g_g)^{-1} \bar{\mathrm{A}}^g_c
	\qquad
	\mathrm{C} = (\mathrm{A}^g_g)^{-1} \operatorname{diag}\big(b^{g_1}, \ldots, b^{g_{N^g}}\big)
\end{equation}
where $b^{g_i}$ holds the entries of $b^g$ on $\Omega^{g_i}$, and $\operatorname{diag}(\cdot)$ places each $b^{g_i}$ in its own column. We call $\mathrm{B}$ the basis matrix and its $Dn_{mor}N^c$ columns \textit{basis vectors}. The column of mortar node $m$ on $\Gamma^{c_j}$ and direction $d$ is the displacement of the grain grids sharing $\Gamma^{c_j}$ when each fine-grid node of $\Gamma^{c_j}$ moves along $d$ by its $w_m$, with all other interfaces clamped and no force acting inside the grain grids. It is, therefore, the discrete harmonic, or minimum-energy, extension of this motion into the grain interiors. The matrix $\mathrm{C}$ is the correction matrix, and its $N^g$ columns are \textit{correction vectors}. The column associated with $\Omega^{g_i}$ is the displacement of $\Omega^{g_i}$ under the residual force defined on it, $b^{g_i}$, with all interfaces clamped. Correction vectors thus account for the residual forces inside the grain grids, which basis vectors exclude.

Since $\mathrm{A}^g_g$ is block diagonal, each basis vector is nonzero only on the grain grids that share its interface (typically two), and each correction vector only on its grain grid. Hence, $\mathrm{B}$, $\mathrm{C}$, and $\mathrm{P}$ are highly sparse. Building $\mathrm{B}$ and $\mathrm{C}$ requires factorizing each $\mathrm{A}^{g_i}_{g_i}$ once, followed by $Dn_{mor}$ solves per interface of $\Omega^{g_i}$ for its basis vectors and one for its correction vector. These solves are decoupled across grain grids and are, therefore, embarrassingly parallel.
\\

We note that, with $\hat{\mathrm{P}}\!=\!\mathrm{W}\mathrm{Q}\mathrm{P}$, the coarse matrix in Eq.~\ref{eq:mg_struct} becomes $\mathrm{A^o}\!=\!\mathrm{P}^\top \mathrm{A_M} \mathrm{P}$, whose size scales with the number of contact interfaces. As shown in~\cite{mehmani2023multiscale, li2023smooth}, $\mathrm{A^o}$ splits into two independent blocks:
\begin{equation} \label{eq:Ao_blocks}
	\mathrm{A^o} =
	\begin{bmatrix}
		\mathrm{S_M} & \mathrm{O} \\
		\mathrm{O} & \mathrm{C}^\top \mathrm{A}^g_g \mathrm{C}
	\end{bmatrix}
	\qquad
	\mathrm{S_M} = \bar{\mathrm{A}}^c_c - \bar{\mathrm{A}}^c_g (\mathrm{A}^g_g)^{-1} \bar{\mathrm{A}}^g_c = \bar{\mathrm{A}}^c_c + \bar{\mathrm{A}}^c_g \mathrm{B}
\end{equation}
where $\mathrm{S_M}$ is the Schur complement of $\mathrm{A_M}$ with respect to the interface unknowns, and $\mathrm{C}^\top \mathrm{A}^g_g \mathrm{C}$ is diagonal. The off-diagonal blocks vanish because $\mathrm{A}^g_g \mathrm{B}\!=\!-\bar{\mathrm{A}}^g_c$ and $\bar{\mathrm{A}}^c_g\!=\!(\bar{\mathrm{A}}^g_c)^\top$. Two consequences follow. First, $\mathrm{M_G}$ forms $\mathrm{S_M}$ explicitly~\cite{mehmani2023multiscale}, whereas substructuring methods typically apply the full interface Schur complement only through its action on vectors~\cite{saad2003book}. This is affordable here because $\mathrm{S_M}$ contains only $Dn_{mor}$ unknowns per interface and is formed from the basis vectors as $\bar{\mathrm{A}}^c_c\!+\!\bar{\mathrm{A}}^c_g\mathrm{B}$, without additional solves on the grain grids. Second, if $\mathrm{C}$ is built from $\hat{b}$, solving the coarse system amounts to performing block elimination on $\mathrm{A_M}x_\mathrm{M}\!=\!b_\mathrm{M}$, such that:
\begin{equation} \label{eq:mg_plmm}
	\mathrm{M}_\mathrm{G}^{-1} \hat{b} = \mathrm{W}\mathrm{Q}\, \mathrm{A}_\mathrm{M}^{-1} \mathrm{Q}^\top \mathrm{W}^\top \hat{b}
\end{equation}
In words, a single application of $\mathrm{M}_\mathrm{G}^{-1}$ to $\hat{b}$ yields the hPLMM approximation~\cite{khan2024high}, which is the Galerkin approximation of $\hat{x}$ in the space of displacement updates interpolated from mortar nodes on contact interfaces.

If $\hat{\mathrm{A}}$ is symmetric positive definite, then so is $\mathrm{A^o}$, because $\hat{\mathrm{P}}$ has full column rank once the vanishing columns of $\mathrm{C}$ (those with $b^{g_i}\!=\!0$) are dropped. By contrast, $\mathrm{M}_\mathrm{G}^{-1}$ is only positive semidefinite, because it annihilates every vector orthogonal to the columns of $\hat{\mathrm{P}}$.
Indeed, $\mathrm{M}_\mathrm{G}^{-1}\hat{\mathrm{A}}$ is the $\hat{\mathrm{A}}$-orthogonal projection onto the coarse space~\cite{saad2003book}, which is why a smoother must remove the error modes that $\mathrm{M_G}$ leaves behind, as noted in Section~\ref{sec:precon_structure}.

\subsection{Fine-grid smoother} \label{sec:local_smoother}

As mentioned in Section~\ref{sec:precon_structure}, we choose $\mathrm{M_L}$ to be the contact-grain smoother proposed in~\cite{li2023smooth}.
It combines two additive Schwarz preconditioners multiplicatively, $\mathrm{M}_\zeta$ on the contact grids and $\mathrm{M}_g$ on the grain grids:
\begin{equation} \label{eq:local_smoother_CG}
	\mathrm{M}_\mathrm{L}^{-1} = \mathrm{M}_\zeta^{-1} + \mathrm{M}_g^{-1}(\mathrm{I} - \hat{\mathrm{A}} \mathrm{M}_\zeta^{-1})
\end{equation}
Here, $\mathrm{M}_\zeta$ first removes the high-frequency errors that concentrate near the contact interfaces (Section~\ref{sec:domain_decomp}), and $\mathrm{M}_g$ then removes those that remain inside the grain grids. Both take the standard additive Schwarz form:
\begin{equation} \label{eq:Mg_Mz}
	\mathrm{M}_\zeta^{-1} = \sum_{k=1}^{N^\zeta} (\mathrm{R}^{\zeta_k})^\top \big(\mathrm{R}^{\zeta_k} \hat{\mathrm{A}} (\mathrm{R}^{\zeta_k})^\top\big)^{-1} \mathrm{R}^{\zeta_k}
	\qquad
	\mathrm{M}_g^{-1} = \sum_{i=1}^{N^g} (\mathrm{R}^{g_i})^\top \big(\mathrm{R}^{g_i} \hat{\mathrm{A}} (\mathrm{R}^{g_i})^\top\big)^{-1} \mathrm{R}^{g_i}
\end{equation}
where the Boolean restriction matrices $\mathrm{R}^{\zeta_k}$ and $\mathrm{R}^{g_i}$ extract the unknowns in $\Omega^{\zeta_k}$ and in the interior of $\Omega^{g_i}$, respectively, and their transposes extend local vectors back to $\Omega$. Building $\mathrm{M_L}$ amounts to factorizing the $N^\zeta\!+\!N^g$ local matrices in Eq.~\ref{eq:Mg_Mz}. Applying it requires $N^\zeta$ contact-grid and then $N^g$ grain-grid solves. The solves in each set are decoupled and thus embarrassingly parallel. Section~\ref{sec:nonlinear_strategy} describes how often $\mathrm{M_L}$ is rebuilt as $\hat{\mathrm{A}}$ evolves.

\subsection{Update strategies} \label{sec:nonlinear_strategy}

Since hyperelasticity and elastoplasticity are nonlinear, the tangent stiffness matrix, $\hat{\mathrm{A}}$, in Eq.~\ref{eq:ls_all} changes across Newton iterations and load steps. We first build $\mathrm{M_G}$ and $\mathrm{M_L}$ at zero load, where $\hat{\mathrm{A}}$ reduces to the linear-elastic stiffness matrix in both problems. As the load increases, $\hat{\mathrm{A}}$ departs from its linear-elastic form, and preconditioners built from an earlier $\hat{\mathrm{A}}$ become increasingly outdated. We therefore adopt the following strategies for updating $\mathrm{M_G}$ and $\mathrm{M_L}$.

For $\mathrm{M_G}$, we propose two options. In the first, denoted by $\mathrm{hPLMM_L}$ (L for linear), we preserve the linear-elastic $\mathrm{M_G}$ built at zero load throughout the entire simulation. In the second, denoted by $\mathrm{hPLMM_N}$ (N for nonlinear), we rebuild $\mathrm{M_G}$ at the first Newton iteration of every load step and reuse it for the remaining iterations. We found that rebuilding $\mathrm{M_G}$ at every Newton iteration would cost more time than it saves. The cost of each rebuild in $\mathrm{hPLMM_N}$ is dominated by recomputing the basis and correction vectors (Section~\ref{sec:global_precon}), which $\mathrm{hPLMM_L}$ avoids. We set the number of mortar nodes per interface to $n_{mor}\!=\!4$. For $n_{mor}\!=\!1$, we denote the two strategies by $\mathrm{PLMM_L}$ and $\mathrm{PLMM_N}$.

As for $\mathrm{M_L}$, we found that rebuilding the smoother at every Newton iteration is unnecessary. In hyperelasticity, $\mathrm{hPLMM_L}$ and $\mathrm{hPLMM_N}$ rebuild $\mathrm{M_L}$ once per load step, at the second Newton iteration, which performed best in our tests. This is because the first iteration captures most of the displacement increment, so the $\hat{\mathrm{A}}$ of the second is already close to its converged form. In elastoplasticity, $\mathrm{hPLMM_N}$ follows the same schedule, whereas $\mathrm{hPLMM_L}$ builds $\mathrm{M_L}$ once at zero load and reuses it throughout, which performed best. Section~\ref{sec:results} compares the above update strategies in terms of GMRES iterations and wall-clock time, and Section~\ref{sec:discussion} gives a criterion for adaptively rebuilding $\mathrm{M_G}$.

\section{Problem set} \label{sec:prob_set}

\begin{figure}[t!]
	\centering
	\includegraphics[width=\linewidth]{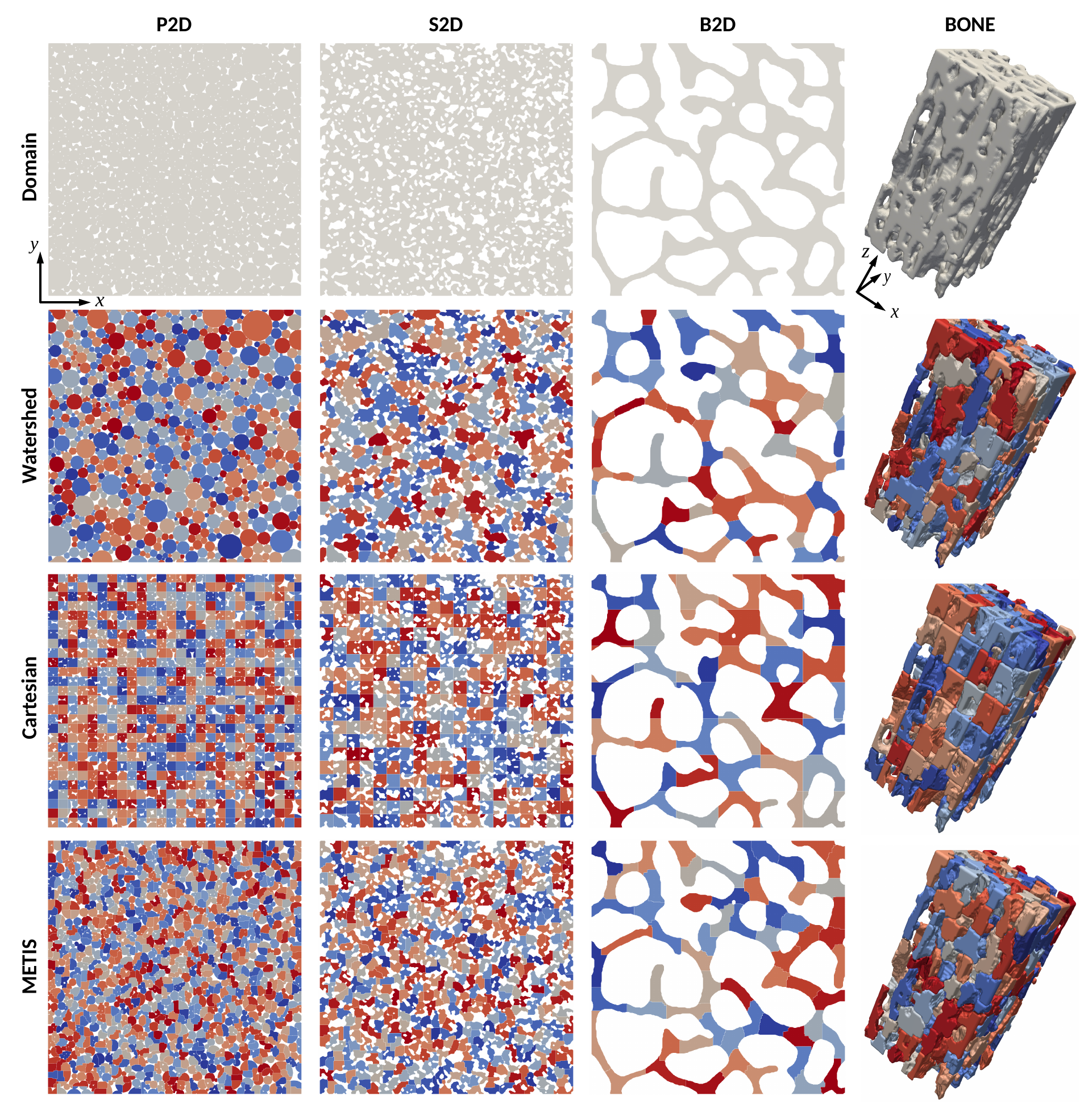}
	\caption{Porous geometries considered for testing the hPLMM preconditioner for hyperelasticity and elastoplasticity. Each domain's geometry (top row) and its grain grids (colored randomly) are illustrated for hPLMM (watershed) and GDSW (Cartesian and METIS).}
	\label{fig:decompositions}
\end{figure}

To test the performance and robustness of the hPLMM preconditioner for hyperelasticity and elastoplasticity, we consider four domains with complex porous microstructures (Fig.~\ref{fig:decompositions}). They include a 2D disk pack (P2D) downscaled from that of~\cite{mehmani2023multiscale}, a 2D cross-section of a sandstone (S2D)~\cite{data2018sand}, and a 2D cross-section (B2D) and a 3D specimen (BONE) of trabecular bone~\cite{data2021bone}. We compare hPLMM against three established preconditioners:

\vspace*{0.2cm}
\textbf{cAMG:} The component-wise algebraic multigrid preconditioner~\cite{white2019twostage} relies on the separate displacement component approximation~\cite{axelsson1978iterative}, which discards the coupling in $\hat{\mathrm{A}}$ between displacements along different coordinate directions. It then builds a separate AMG preconditioner for each direction. Here, we use the implementation of~\cite{khan2025hPLMM}, based on the iFEM package~\cite{Chen2008ifem}, which applies one V-cycle with a modified Ruge-St\"{u}ben coarsening~\cite{ruge1987algebraic} and two Gauss-Seidel pre- and post-smoothing steps per level.\footnote{In~\cite{khan2025hPLMM}, it was stated that cAMG applied one V-cycle with one Gauss-Seidel pre- and post-smoothing step per level. In fact, 10~V-cycles with three pre- and post-smoothing steps per level were applied therein.} We rebuild cAMG from the current $\hat{\mathrm{A}}$ once per load step, at the second Newton iteration, following the same update rule as for the $\mathrm{M_L}$ of hPLMM (Section~\ref{sec:nonlinear_strategy}).

\vspace*{0.2cm}
\textbf{SA-AMG:} The smoothed-aggregation algebraic multigrid preconditioner~\cite{vanek1996algebraic} builds its coarse levels by aggregating fine-grid nodes and smoothing the resulting prolongation matrices. Unlike cAMG, it retains the coupling between displacement components and uses the rigid-body modes as its near-null space. Here, we use our own implementation of the smoothed-aggregation solver of PyAMG~\cite{bell2023pyamg} with its default settings, which applies one V-cycle with one symmetric block Gauss-Seidel pre- and post-smoothing step per level. We denote by $\mathrm{SA\text{-}AMG_N}$ the variant rebuilt as cAMG is, and by $\mathrm{SA\text{-}AMG_L}$ the variant that retains the multigrid hierarchy built at zero load.

\vspace*{0.2cm}
\textbf{GDSW:} The generalized Dryja-Smith-Widlund preconditioner~\cite{dohrmann2008domain} is a two-level overlapping Schwarz method that resembles PLMM~\cite{khan2025hPLMM}. It decomposes the domain into non-overlapping subdomains. Its coarse preconditioner, $\mathrm{M_G}$, projects onto the space spanned by discrete harmonic extensions of rigid-body modes from the interfaces between subdomains into their interiors. Its smoother, $\mathrm{M_L}$, is an additive Schwarz preconditioner on overlapping subdomains, obtained by dilating the non-overlapping ones by a prescribed number of element layers. The described $\mathrm{M_G}$ and $\mathrm{M_L}$ are combined additively. Following~\cite{khan2025hPLMM}, we make two changes so that GDSW and hPLMM can be compared on equal terms. First, we build $\mathrm{M_G}$ as in Section~\ref{sec:global_precon}, with the rigid-body modes of each interface (translations and, unlike~\cite{khan2025hPLMM}, rotations) as its coarse unknowns. Second, we combine $\mathrm{M_G}$ and $\mathrm{M_L}$ multiplicatively via Eq.~\ref{eq:multi_precond}. Our modified GDSW then differs from hPLMM in its decomposition, smoother, and coarse interface unknowns.

For GDSW, we decompose each domain either by a Cartesian partition that slices it along the coordinate axes regardless of where geometric constrictions lie or by using the multilevel $k$-way partitioning of METIS~\cite{karypis1998multilevel}.
We denote the resulting preconditioners by C-GDSW and M-GDSW, respectively. METIS divides each domain into subdomains of nearly equal size while minimizing the total length (in 2D) or area (in 3D) of the interfaces between them.
Like watershed, it thus favors cuts at constrictions, but balancing the subdomain sizes also places some cuts away from them.
For both decompositions, the subdomains of $\mathrm{M_L}$ are dilated by 6 pixels in 2D and 2 voxels in 3D, the half-width of a contact grid of hPLMM (Section~\ref{sec:domain_decomp}).
We also apply both update strategies of Section~\ref{sec:nonlinear_strategy} to GDSW and denote the resulting variants with the same subscripts (e.g., $\mathrm{C\text{-}GDSW_L}$ and $\mathrm{M\text{-}GDSW_N}$).

\begin{figure}[t!]
	\centering
	\includegraphics[width=0.7\linewidth]{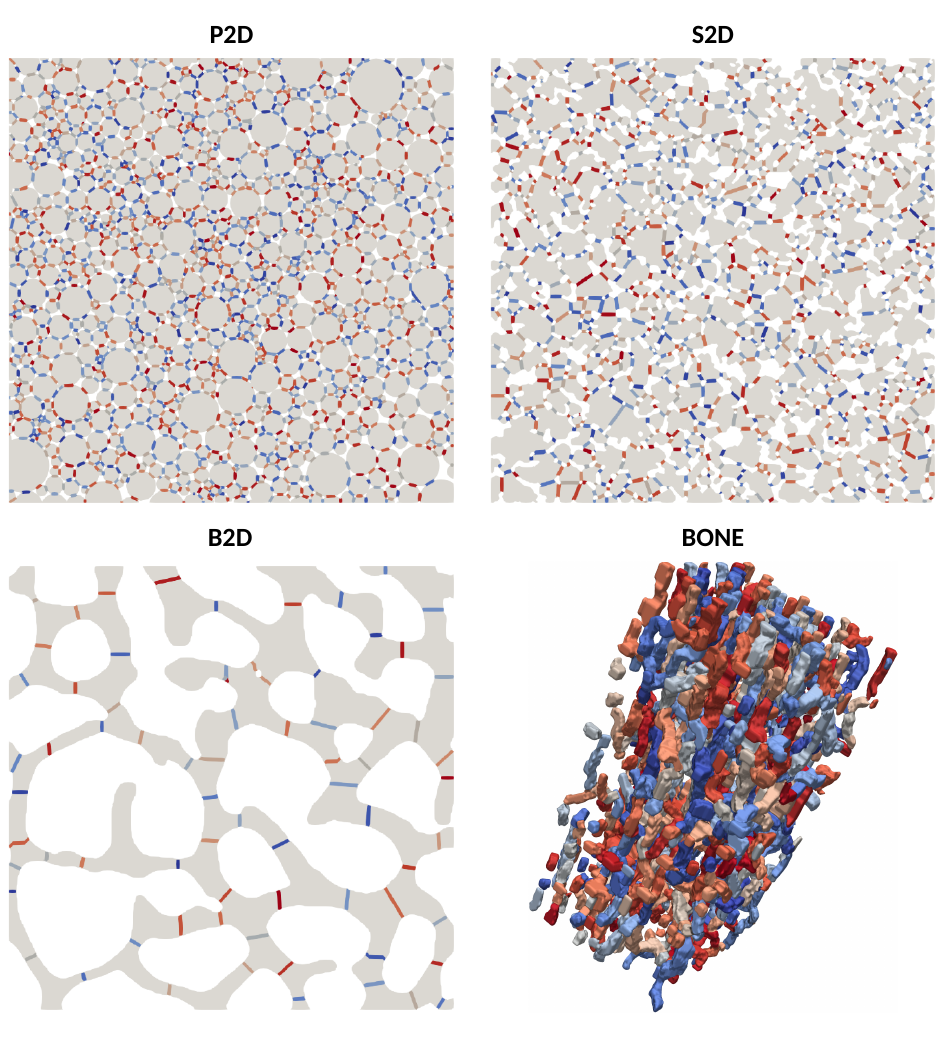}
	\caption{Contact grids constructed by hPLMM for each domain, colored randomly. Each contact grid envelops an interface between adjacent grain grids, where high-frequency errors concentrate after every application of the coarse preconditioner, $\mathrm{M_G}$.}
	\label{fig:decomp_dual}
\end{figure}

\vspace*{0.2cm}
Table~\ref{tab:decompositions} lists the physical size of each domain, the number of fine-grid finite elements ($n_{elem}$) and nodes ($n_{node}$), and the number of grain grids ($N^g$) and contact grids ($N^\zeta$) for hPLMM. For GDSW, which has no contact grids, we also call the subdomains grain grids. Their number, $N^g$, is comparable to that of hPLMM. Figs.~\ref{fig:decompositions} and~\ref{fig:decomp_dual} show the domains alongside their grain grids and contact grids, respectively. Although hPLMM is parallelizable (Sections~\ref{sec:global_precon} and~\ref{sec:local_smoother}), we run the simulations in serial to compare the preconditioners independently of their parallel implementation. All simulations were performed on Intel\textsuperscript{\textregistered} Xeon\textsuperscript{\textregistered} Gold 6430 (2D) and Gold 6342 (BONE) CPUs.

\begin{table}[b!]\centering
	\caption{Geometric and fine/coarse-grid information of the domains in Fig.~\ref{fig:decompositions}. Included are the domain size, the number of elements and nodes, the number of grain grids and contact grids for hPLMM, and the number of grain grids for GDSW with Cartesian and METIS decompositions.}
	{\small
		\begin{tabular}{ P{1.5cm} | P{2.4cm} | P{1.7cm} | P{1.7cm} | P{2.0cm} | P{2.0cm} | P{2.2cm} | P{2.2cm} |}
			\cline{2-8}
			{} & Domain size (mm) & $n_{elem}$ & $n_{node}$ & $N^g$, hPLMM & $N^\zeta$, hPLMM & $N^g$, C-GDSW & $N^g$, M-GDSW  \\
			\hline
			\rowcolor[gray]{0.9}\multicolumn{1}{|c|}{P2D} 
			& 18 $\times$ 18 &  3,028,449 & 3,075,164 & 864 & 2,129 & 849 & 864 \\
			\hline
			\multicolumn{1}{|c|}{S2D} 
			& 15 $\times$ 15 & 1,728,083 & 1,780,830 & 496 & 1,155 & 518 & 496 \\
			\hline
			\rowcolor[gray]{0.9}\multicolumn{1}{|c|}{B2D}
			& 7 $\times$ 7 & 909,006 & 924,594 & 61 & 73 & 60 & 61 \\
			\hline
			\multicolumn{1}{|c|}{BONE} 
			& 1 $\times$ 1 $\times$ 2 & 1,151,899 & 1,357,633 & 229 & 974 & 227 & 229 \\
			\hline
		\end{tabular}
	}
	\label{tab:decompositions}
\end{table}

We solve Eq.~\ref{eq:ls_all} with right-preconditioned GMRES without restart,\footnote{In~\cite{mehmani2023multiscale, li2023smooth}, it was stated that right-preconditioned GMRES used a restart value of 20. In fact, no restart was used therein.} until the relative residual ($\|\hat{b}-\hat{\mathrm{A}}\hat{x}\|/\|\hat{b}_0\|$) drops below $10^{-9}$, similar to our previous works~\cite{li2023smooth, khan2025hPLMM}. Here, $\hat{b}_0$ is the residual force vector at the first Newton iteration of the load step. Since $\|\hat{b}\|$ decreases as Newton converges, normalizing by it would tighten the tolerance at later Newton iterations and waste GMRES iterations on accuracy that Newton does not need. Runs whose performance was clearly not competitive were terminated before the final load step. To break down the cost of each preconditioner, we record the following wall-clock times (WCTs) per load step, each summed over its Newton iterations:

\vspace*{0.2cm}
\begin{description}[font=\normalfont\bfseries\boldmath, labelindent=\parindent, labelwidth=2.4em, labelsep=0.4em, leftmargin=!, align=right, topsep=0pt, partopsep=0pt, parsep=0pt, itemsep=0.2cm]
	\item[$\mathrm{T_{M_G}}$:] Time to build the coarse preconditioner, $\mathrm{M_G}$. For cAMG and SA-AMG, this is the multigrid setup.
	\item[$\mathrm{T_{M_L}}$:] Time to build the smoother, $\mathrm{M_L}$. For PLMM and GDSW, this is dominated by factorizing their local matrices. For cAMG and SA-AMG, $\mathrm{T_{M_L}}\!\approx\!0$, since the Gauss-Seidel smoothers used require no factorization.
	\item[$\mathrm{T_{sol}}$:] Time spent by GMRES itself, including the application of the preconditioner used.
\end{description}
\vspace*{0.2cm}

\noindent The sum of the above times, $\mathrm{T_{tot}}$, excludes the assembly of $\hat{\mathrm{A}}$ and $\hat{b}$, which does not depend on the preconditioner. In~\ref{sec:appendix_a}, we validate our fine-grid solver on Cook's membrane, a classical benchmark for both hyperelasticity and elastoplasticity. Below, we describe the material parameters and boundary conditions of both problems.

\vspace*{0.2cm}
\textbf{Hyperelasticity:} We set the Mooney-Rivlin constants (Section~\ref{subsec:hyperelasticity}) to $C_1\!=\!C_2\!=\!24.038$~MPa, which give an initial shear modulus of $\mu\!=\!2(C_1\!+\!C_2)\!=\!96.15$~MPa. To test the preconditioner under different levels of compressibility, we consider two Poisson's ratios, $\nu\!=\!0.4$ and $\nu\!=\!0.49$, which correspond to bulk moduli of $\kappa\!=\!448.7$ and $4775.4$~MPa, respectively. All domains are loaded quasi-statically. The 2D domains are subjected to tension, with the bottom boundary fixed ($\bs{u}\!=\!\bs{0}$) and the top boundary displaced by $\bs{u}\!=\!(0,u_D)$, where $u_D$ increases monotonically from zero. BONE is subjected to torsion, with its bottom surface clamped and its top surface rotated in its own plane about its centroid by an angle $\theta$, which also increases monotonically from zero. All other boundaries are traction-free.

\vspace*{0.2cm}
\textbf{Elastoplasticity:} The Young's modulus, Poisson's ratio, and yield stress are $E\!=\!1430$~MPa, $\nu\!=\!0.3$, and $\sigma_Y\!=\!50$~MPa. To test the preconditioner under different levels of hardening, we consider two hardening moduli, $H\!=\!400$ and $40$~MPa, which reduce the tangent stiffness along the flow direction after yielding to about 20\% and 2\% of its elastic value, respectively (Section~\ref{subsec:discretization}). The smaller $H$ is, the stronger the nonlinearity. As in hyperelasticity, the domains are loaded quasi-statically under the same boundary conditions for the 2D domains and BONE.
We stretch the 2D domains up to a nominal strain of 20\% (i.e., $u_D$ over the domain height), outside the usual range of small-strain theory, to test the preconditioners once yielding has spread well beyond the geometric constrictions (Section~\ref{sec:res_elasto}).

\section{Results} \label{sec:results}

We present the results for hyperelasticity first (Section~\ref{sec:res_hyper}) and then for elastoplasticity (Section~\ref{sec:res_elasto}), comparing hPLMM ($n_{mor}\!=\!4$) and PLMM ($n_{mor}\!=\!1$) against cAMG, SA-AMG, and GDSW with Cartesian (C-GDSW) and METIS (M-GDSW) decompositions. Recall that the subscripts L and N denote the two update strategies of Section~\ref{sec:nonlinear_strategy}. Namely, L means that $\mathrm{M_G}$ (or the multigrid hierarchy of SA-AMG) is built once from the linear-elastic stiffness, and N means it is rebuilt at every load step. For clarity, C-GDSW and cAMG appear only in Tables~\ref{tab:hyper_ttot} and~\ref{tab:elasto_ttot}, where they prove slower than M-GDSW and SA-AMG, respectively, in every test that reached the end load.

\begin{figure}[t!]
	\centering
	\includegraphics[width=0.75\linewidth]{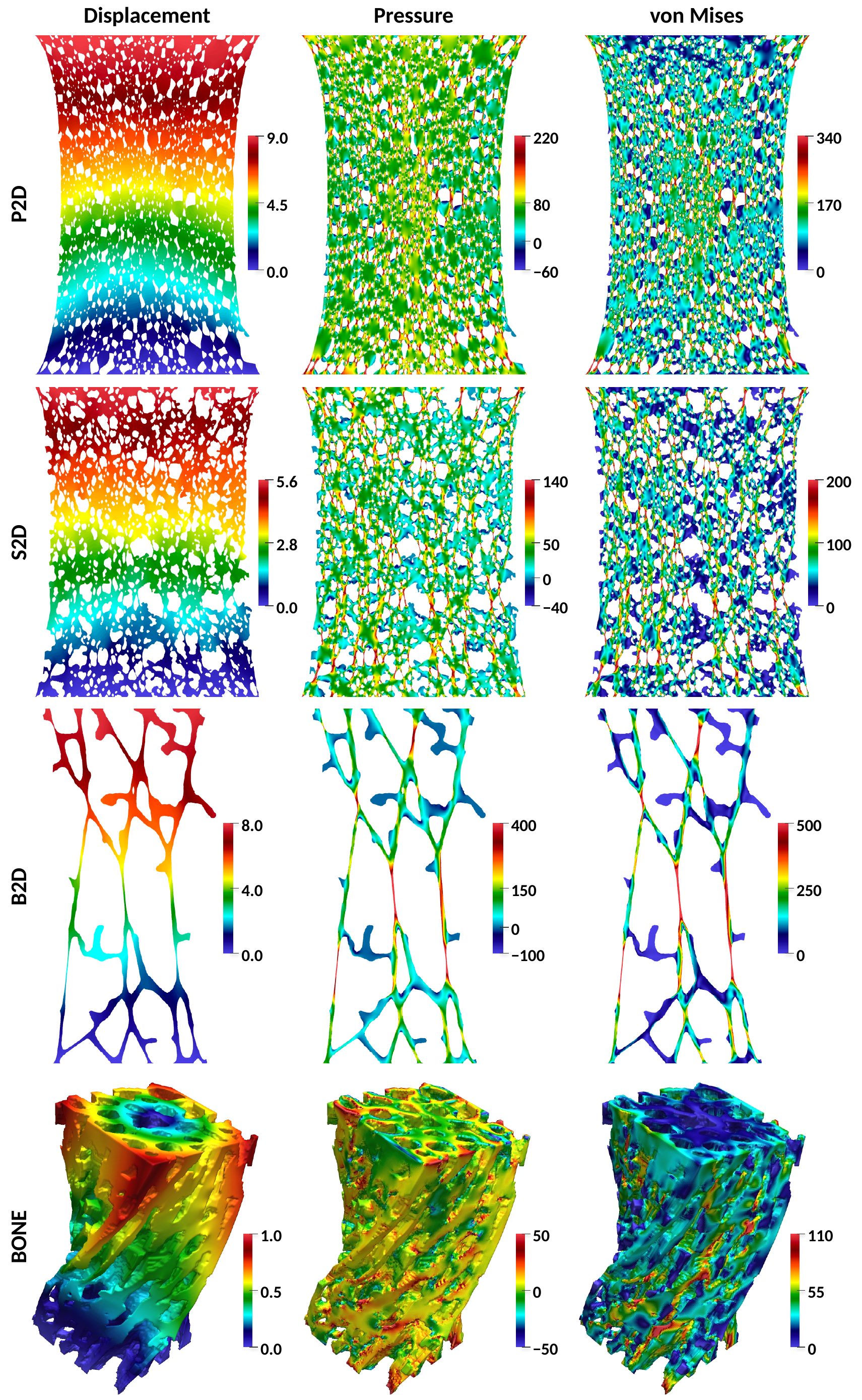}
	\caption{Displacement magnitude (mm), pressure (MPa), and von Mises stress (MPa) for hyperelasticity ($\nu\!=\!0.49$), shown on the deformed configuration. The loads are $u_D\!=\!9.0$, 5.5, and 7.8~mm for P2D, S2D, and B2D, and $\theta\!=\!83^{\circ}$ for BONE.}
	\label{fig:hyper_sol}
\end{figure}

\begin{figure}[t!]
	\centering
	\makebox[\linewidth][l]{\includegraphics[width=1.106\linewidth]{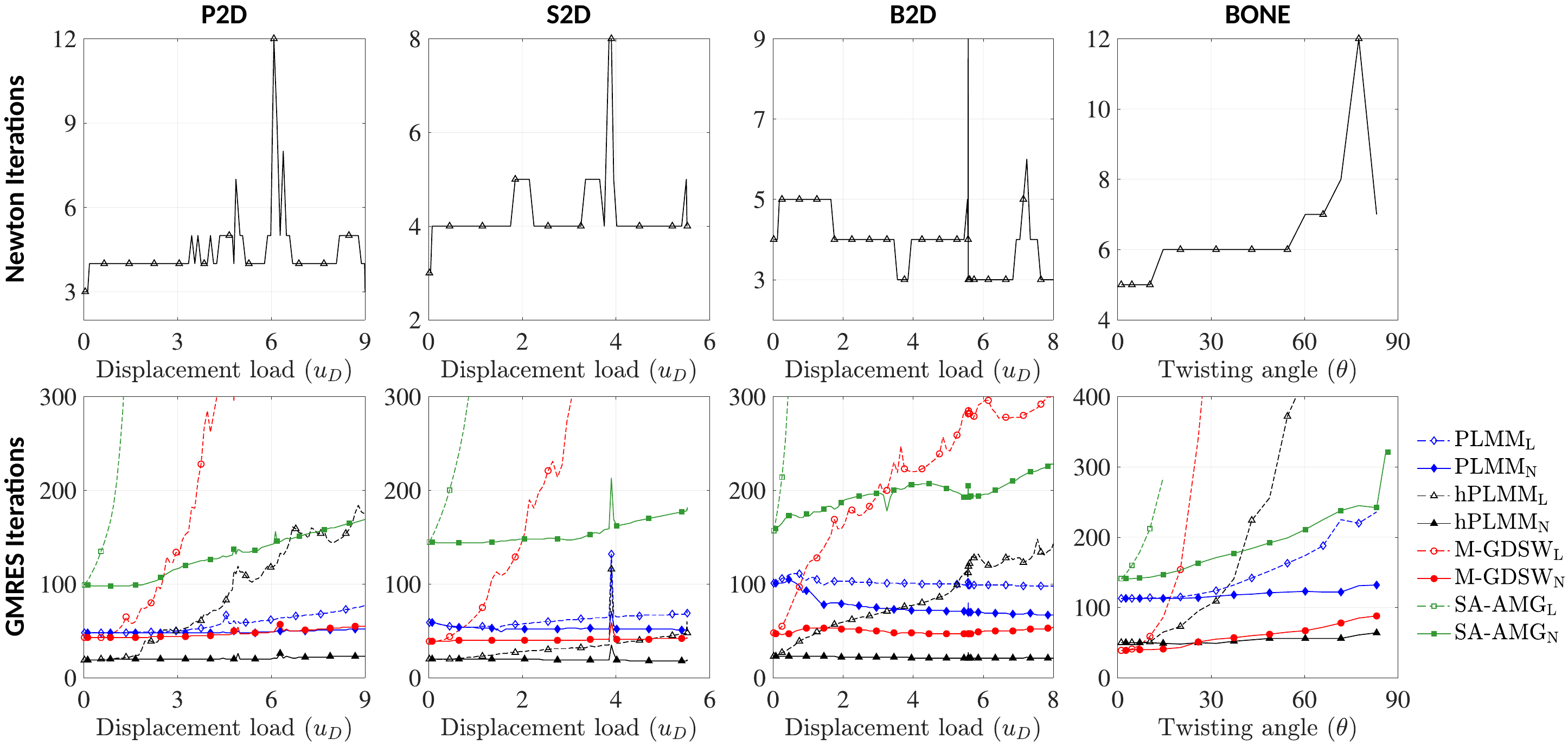}}
	\caption{Newton and GMRES iterations for hyperelasticity ($\nu\!=\!0.49$). Top: Newton iterations per load step, which are practically the same for all preconditioners. Bottom: GMRES iterations at the first Newton iteration of each load step.}
	\label{fig:hyper_gmres}
\end{figure}

\begin{figure}[t!]
	\centering
	\makebox[\linewidth][l]{\includegraphics[width=1.107\linewidth]{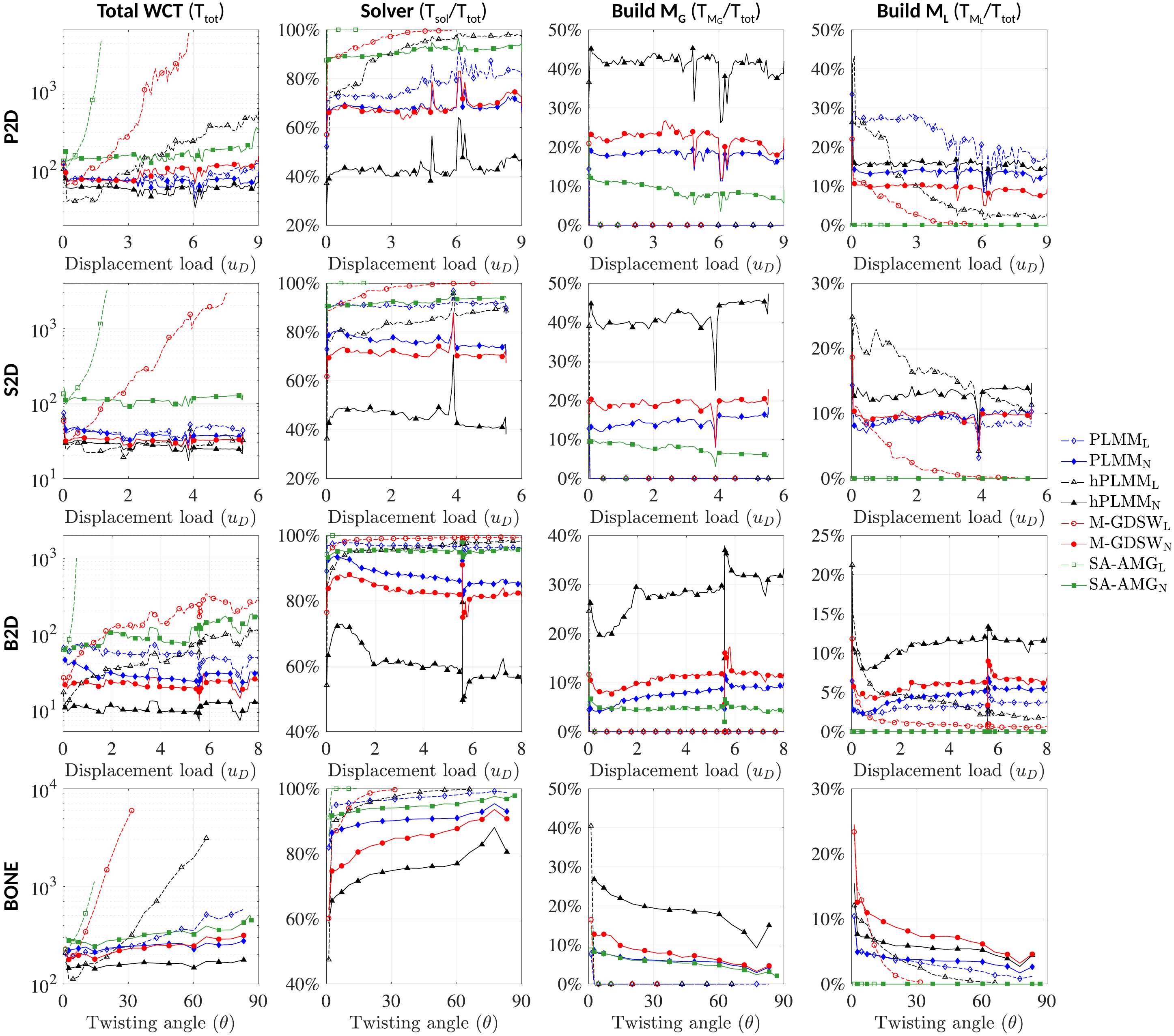}}
	\caption{WCTs for hyperelasticity ($\nu\!=\!0.49$). From left to right, $\mathrm{T_{tot}}$ (s) per Newton iteration and the ratios $\mathrm{T_{sol}}/\mathrm{T_{tot}}$, $\mathrm{T_{M_G}}/\mathrm{T_{tot}}$, and $\mathrm{T_{M_L}}/\mathrm{T_{tot}}$.}
	\label{fig:hyper_wct}
\end{figure}

\begin{figure}[t!]
	\centering
	\makebox[\linewidth][l]{\includegraphics[width=1.108\linewidth]{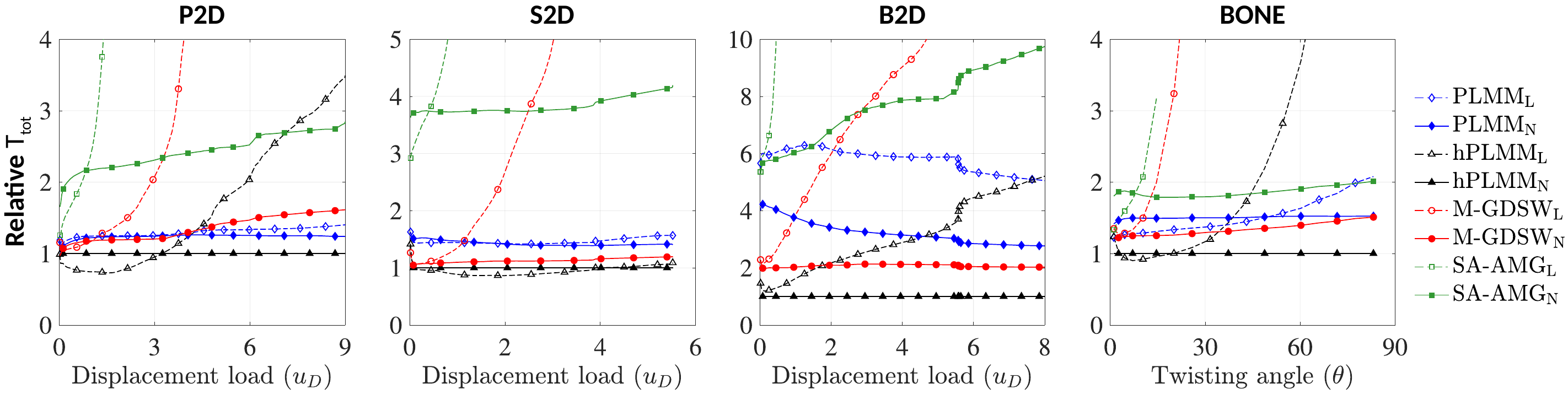}}
	\caption{Relative $\mathrm{T_{tot}}$ for hyperelasticity ($\nu\!=\!0.49$), defined as the cumulative $\mathrm{T_{tot}}$ of each preconditioner divided by that of $\mathrm{hPLMM_N}$.}
	\label{fig:hyper_performance}
\end{figure}

\begin{figure}[b!]\centering
	\captionof{table}{Cumulative $\mathrm{T_{tot}}$ at the end load for hyperelasticity, normalized by that of the fastest preconditioner in each row (bold). L and N denote the update strategies. An asterisk marks a simulation stopped before the end load, whose entry corresponds to the load at which it was stopped.}
	\label{tab:hyper_ttot}
	{\small\renewcommand{\arraystretch}{1.3}
		\begin{tabular}{ P{1.3cm} | P{1.35cm} | P{1.35cm} | P{1.35cm} | P{1.35cm} | P{1.35cm} | P{1.35cm} | P{1.35cm} | P{1.35cm} | P{1.35cm} | P{1.35cm} | P{1.35cm} |}
			\cline{2-12}
			{} & \multicolumn{2}{c|}{PLMM} & \multicolumn{2}{c|}{hPLMM} & \multicolumn{2}{c|}{C-GDSW} & \multicolumn{2}{c|}{M-GDSW} & \multicolumn{2}{c|}{SA-AMG} & \multirow{2}{*}{cAMG} \\
			\cline{2-11}
			{} & L & N & L & N & L & N & L & N & L & N & \\
			\hline
			\rowcolor[gray]{0.9}\multicolumn{12}{|c|}{$\nu\!=\!0.4$} \\
			\hline
			\multicolumn{1}{|c|}{P2D} & \textbf{1.00} & 1.29 & 1.68 & 1.24 & 3.09 & 2.34 & 1.72 & 1.54 & 18.20$^*$ & 2.10 & 4.63 \\
			\hline
			\multicolumn{1}{|c|}{S2D} & 1.09 & 1.08 & \textbf{1.00} & 1.18 & 2.80 & 1.58 & 1.41 & 1.19 & 24.12$^*$ & 2.44 & 6.15 \\
			\hline
			\multicolumn{1}{|c|}{B2D} & 3.28 & 2.20 & 1.65 & \textbf{1.00} & 4.63 & 2.45 & 2.73 & 1.64 & 56.71$^*$ & 3.99 & 9.87 \\
			\hline
			\multicolumn{1}{|c|}{BONE} & 1.21 & 1.20 & \textbf{1.00} & 1.02 & 4.56 & 1.97 & 3.35 & 1.26 & 13.27$^*$ & 1.16 & 2.71 \\
			\hline
			\rowcolor[gray]{0.9}\multicolumn{12}{|c|}{$\nu\!=\!0.49$} \\
			\hline
			\multicolumn{1}{|c|}{P2D} & 1.40 & 1.24 & 3.49 & \textbf{1.00} & 15.23$^*$ & 2.46 & 15.24$^*$ & 1.61 & 10.28$^*$ & 2.84 & 7.14 \\
			\hline
			\multicolumn{1}{|c|}{S2D} & 1.57 & 1.41 & 1.09 & \textbf{1.00} & 25.85$^*$ & 2.33 & 27.07$^*$ & 1.20 & 18.50$^*$ & 4.20 & 13.37 \\
			\hline
			\multicolumn{1}{|c|}{B2D} & 5.05 & 2.77 & 5.21 & \textbf{1.00} & 28.98 & 4.32 & 15.71 & 2.03 & 22.99$^*$ & 9.75 & 20.95 \\
			\hline
			\multicolumn{1}{|c|}{BONE} & 2.08 & 1.53 & 4.96$^*$ & \textbf{1.00} & 21.38$^*$ & 2.45 & 9.74$^*$ & 1.51 & 3.17$^*$ & 2.01 & 4.25 \\
			\hline
		\end{tabular}
	}
\end{figure}

\subsection{Hyperelasticity} \label{sec:res_hyper}

We focus on hyperelasticity with Poisson's ratio $\nu\!=\!0.49$, whose near-incompressibility makes the linear systems more difficult to solve (Section~\ref{subsec:discretization}), and report the results for $\nu\!=\!0.4$ in~\ref{sec:appendix_hyper}. Fig.~\ref{fig:hyper_sol} shows the displacement magnitude, pressure ($\mathrm{tr}\,\bs{\sigma}/3$), and von Mises stress at large loads. Similar to linear elasticity~\cite{mehmani2021multiscale, khan2023order}, we see that stresses concentrate at geometric constrictions of the solid. This is where hPLMM places its contact interfaces and where its contact grids remove the high-frequency errors that $\mathrm{M_G}$ leaves behind after each application (Section~\ref{sec:domain_decomp}).

Fig.~\ref{fig:hyper_gmres} shows the number of Newton iterations per load step and the number of GMRES iterations in the first linear solve of each step. Newton converges in 3 to 7 iterations for most load steps, apart from a few isolated spikes (up to 12 on P2D and BONE), likely owing to the adaptive load steps used. Focusing on the GMRES iterations, one of the main results is that $\mathrm{hPLMM_N}$ needs the fewest iterations on all four domains (tied with $\mathrm{M\text{-}GDSW_N}$ on BONE). This number stays near 20 on all 2D domains throughout the loading process, whereas $\mathrm{PLMM_N}$, $\mathrm{M\text{-}GDSW_N}$, and $\mathrm{SA\text{-}AMG_N}$ need about 2.9, 2.2, and 7.8 times as many iterations, respectively. On BONE, $\mathrm{PLMM_N}$ and $\mathrm{SA\text{-}AMG_N}$ need 2.2 and 3.4 times as many iterations as $\mathrm{hPLMM_N}$. Using the smoother $\mathrm{M_L}$ alone, without $\mathrm{M_G}$, requires about 10 (BONE) to over 40 (P2D) times as many iterations as $\mathrm{hPLMM_N}$ (\ref{sec:appendix_hyper}), which rules it out as a competitor.

A second result is that the L variants, whose $\mathrm{M_G}$ is never updated, degrade at very different rates as the stiffness matrix $\hat{\mathrm{A}}$ departs from its linear-elastic form. The GMRES iterations of $\mathrm{PLMM_L}$ grow very slowly, rarely exceeding 1.5 times those of $\mathrm{PLMM_N}$ on the 2D domains and 1.8 times on BONE. $\mathrm{hPLMM_L}$ starts with as few iterations as $\mathrm{hPLMM_N}$ but ends with 2.7 (S2D) to 10 (BONE) times as many. $\mathrm{M\text{-}GDSW_L}$ degrades even faster on all domains but B2D, needing 11 (BONE) to 19 (S2D) times the iterations of $\mathrm{M\text{-}GDSW_N}$ by the end of its runs. Lastly, $\mathrm{SA\text{-}AMG_L}$ needs 1.9 (BONE) to 8.0 (P2D) times the iterations of $\mathrm{SA\text{-}AMG_N}$ already within the first quarter of the loading, where we stopped its runs. Hence, among the L variants, only $\mathrm{PLMM_L}$ remains robust as the load increases.

Figs.~\ref{fig:hyper_wct} and~\ref{fig:hyper_performance} compare the WCTs. Fig.~\ref{fig:hyper_wct} shows $\mathrm{T_{tot}}$ per Newton iteration and its breakdown into $\mathrm{T_{sol}}$, $\mathrm{T_{M_G}}$, and $\mathrm{T_{M_L}}$. Fig.~\ref{fig:hyper_performance} shows the $\mathrm{T_{tot}}$ of each preconditioner summed over all load steps up to a given load, relative to that of $\mathrm{hPLMM_N}$ (the fastest preconditioner), and Table~\ref{tab:hyper_ttot} lists these values at the end load. Summing over the load steps smooths out the step-to-step variability of the timings. By this measure, $\mathrm{hPLMM_N}$ outperforms $\mathrm{PLMM_N}$, $\mathrm{M\text{-}GDSW_N}$, and $\mathrm{SA\text{-}AMG_N}$ on all four domains, which take about 1.7, 1.6, and 4.7 times as long on average, respectively. $\mathrm{hPLMM_L}$, which avoids rebuilding $\mathrm{M_G}$, is even faster at small loads on P2D, S2D, and BONE (i.e., by up to 27\%) but degrades and ends up taking 1.1 (S2D) to 5.2 (B2D) times as long as $\mathrm{hPLMM_N}$. $\mathrm{PLMM_L}$ degrades more slowly but still takes 1.4 (P2D) to 5.1 (B2D) times as long, and the L variants of M-GDSW and SA-AMG take 3.2 to 27 times as long. Rebuilding $\mathrm{M_G}$ at every load step is therefore justified for large deformations of nearly incompressible solids. For $\nu\!=\!0.4$, by contrast, either $\mathrm{PLMM_L}$ or $\mathrm{hPLMM_L}$ emerges as the fastest on all domains except B2D (Table~\ref{tab:hyper_ttot} and~\ref{sec:appendix_hyper}).

The WCT breakdown in Fig.~\ref{fig:hyper_wct} shows where this time is spent. For all preconditioners but $\mathrm{hPLMM_N}$, the larger number of GMRES iterations causes $\mathrm{T_{sol}}$ to dominate (i.e., at least 69\% of $\mathrm{T_{tot}}$). In $\mathrm{hPLMM_N}$, rebuilding $\mathrm{M_G}$ takes a larger share (i.e., 28\% to 41\% on the 2D domains and 18\% on BONE), and rebuilding $\mathrm{M_L}$ once per load step takes 6\% to 16\%. The additional mortar nodes make $\mathrm{M_G}$ more expensive to build than in $\mathrm{PLMM_N}$ (i.e., 1.4 to 2.1 times the cost), but the saved GMRES iterations more than offset this cost. On BONE, where $\mathrm{hPLMM_N}$ and $\mathrm{M\text{-}GDSW_N}$ tie in GMRES iterations, $\mathrm{M\text{-}GDSW_N}$ still takes 1.5 times as long, because its dilated subdomains make $\mathrm{M_L}$ more expensive to build and apply. We note that rebuilding $\mathrm{M_L}$ at every Newton iteration (tested on B2D and BONE) changes the total GMRES iterations of $\mathrm{PLMM_L}$ and $\mathrm{hPLMM_L}$ by at most 7\% but increases $\mathrm{T_{M_L}}$ by 3.6 to 6.6 times.

We attribute the fewer GMRES iterations of $\mathrm{hPLMM_N}$, and hence its lower $\mathrm{T_{tot}}$, primarily to two factors. First, the contact interfaces sit at the geometric constrictions, where the deformation, and thus the change in $\hat{\mathrm{A}}$, concentrates (Fig.~\ref{fig:hyper_sol}). There, the contact grids of $\mathrm{M_L}$ remove the errors that $\mathrm{M_G}$ leaves behind. Second, the four mortar nodes per interface allow $\mathrm{M_G}$ to capture the rotation and bending of the interfaces, whereas PLMM captures only their translation. On BONE, the METIS cuts are similar to those of watershed (Fig.~\ref{fig:decompositions}), which likely explains why $\mathrm{M\text{-}GDSW_N}$ ties with $\mathrm{hPLMM_N}$. Moreover, the extra mortar nodes are the likely reason why $\mathrm{hPLMM_L}$ degrades faster than $\mathrm{PLMM_L}$. Since the deformation concentrates at the interfaces, a finer description of their displacement, fixed at zero load, becomes outdated sooner, leaving high-frequency errors for $\mathrm{M_L}$ to remove. Consistent with this, the degradation grows with the number of mortar nodes but does not seem to depend on the decomposition (Section~\ref{sec:disc_hplmm}).

\begin{figure}[t!]
	\centering
	\includegraphics[width=0.75\linewidth]{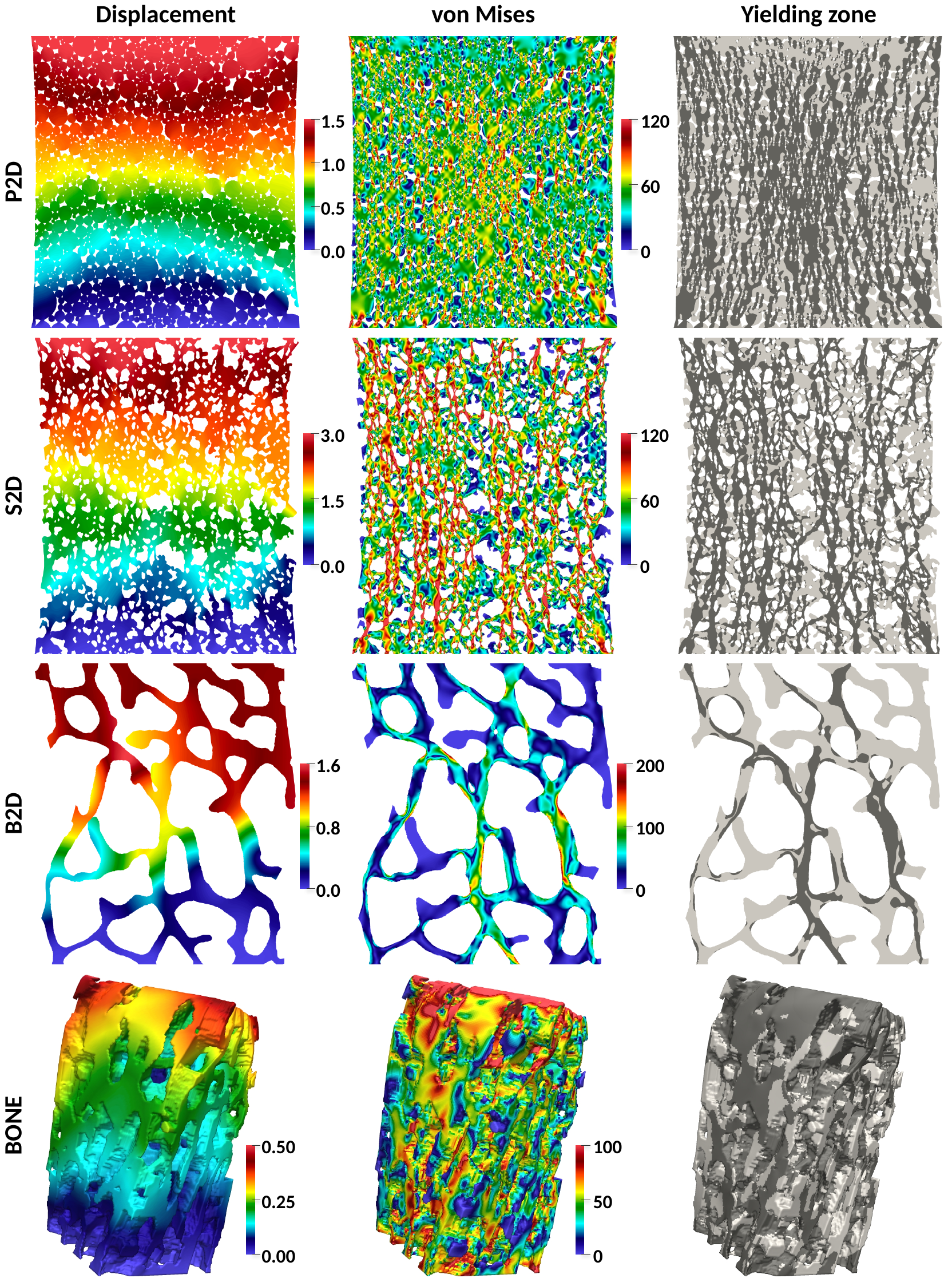}
	\caption{Displacement magnitude (mm), von Mises stress (MPa), and yielding zones (dark gray) for elastoplasticity ($H\!=\!400$~MPa) at large loads. The loads are $u_D\!=\!1.5$, 3.0, and 1.4~mm for P2D, S2D, and B2D, and $\theta\!=\!42^{\circ}$ for BONE.}
	\label{fig:elasto_sol}
\end{figure}

\begin{figure}[t!]
	\centering
	\makebox[\linewidth][l]{\includegraphics[width=1.097\linewidth]{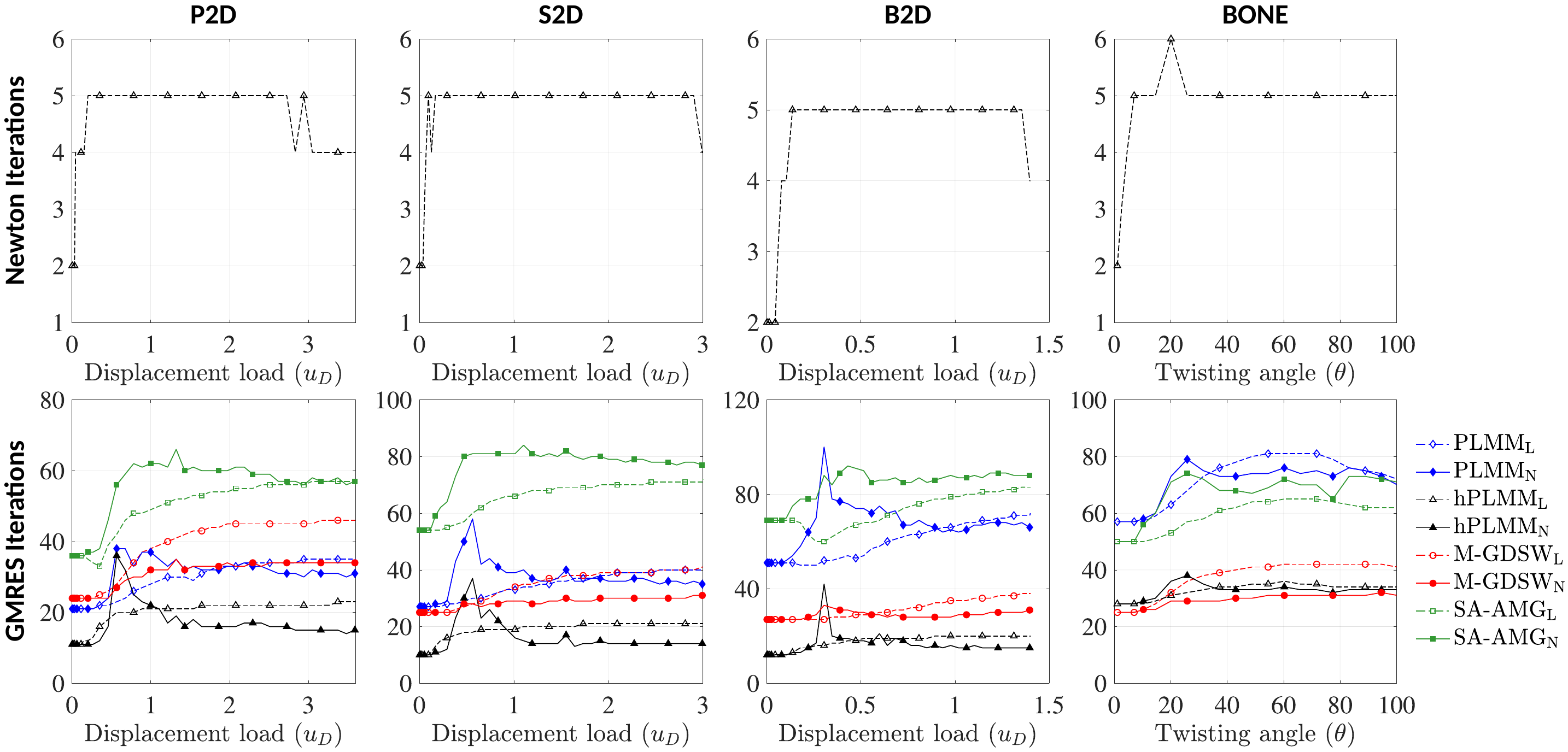}}
	\caption{Newton and GMRES iterations for elastoplasticity ($H\!=\!400$~MPa). Top: Newton iterations per load step, which are the same for all preconditioners. Bottom: GMRES iterations at the first Newton iteration of each load step.}
	\label{fig:elasto_gmres}
\end{figure}

\begin{figure}[t!]
	\centering
	\makebox[\linewidth][l]{\includegraphics[width=1.108\linewidth]{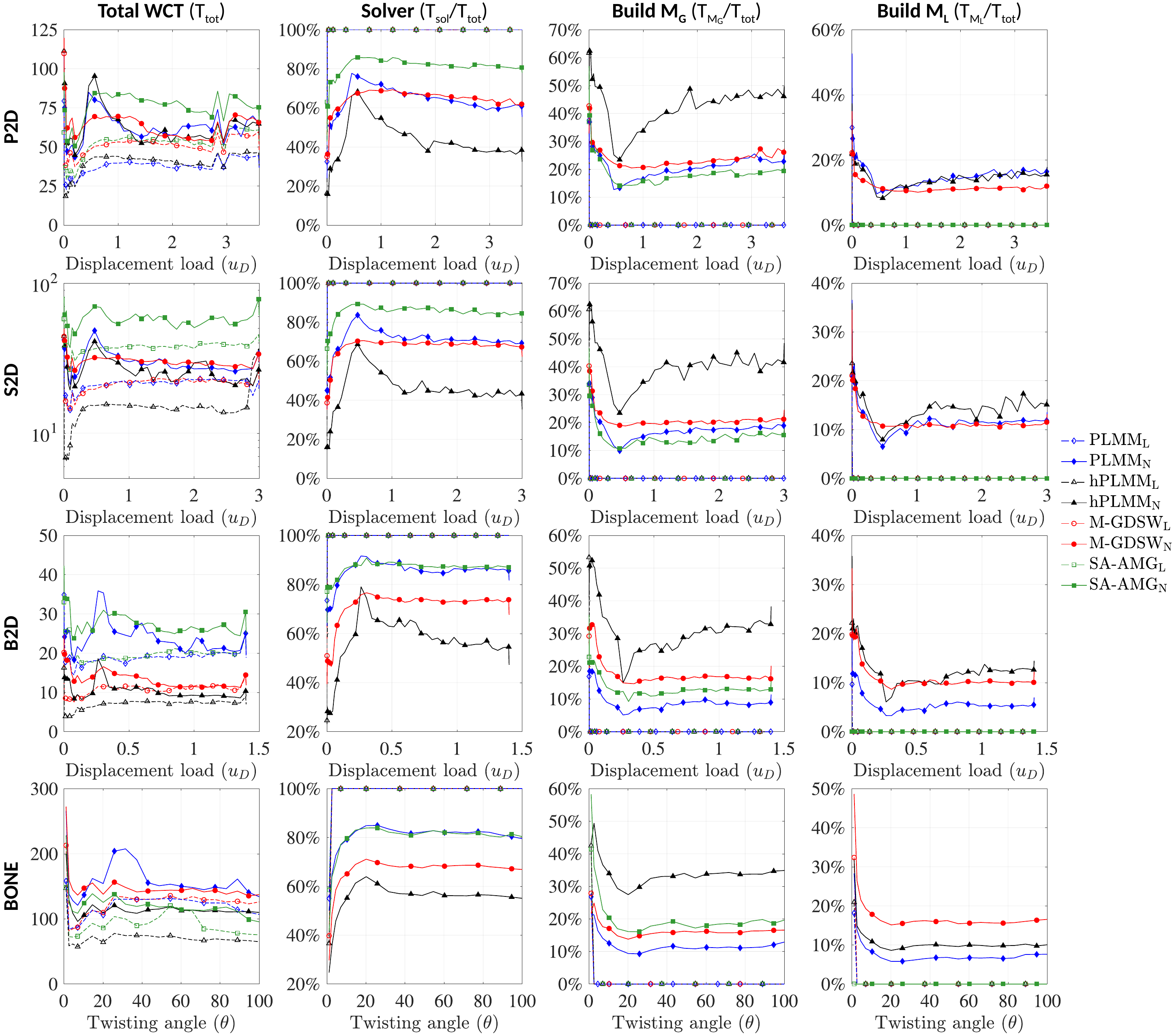}}
	\caption{WCTs for elastoplasticity ($H\!=\!400$~MPa). From left to right, $\mathrm{T_{tot}}$ (s) per Newton iteration, $\mathrm{T_{sol}}/\mathrm{T_{tot}}$, $\mathrm{T_{M_G}}/\mathrm{T_{tot}}$, and $\mathrm{T_{M_L}}/\mathrm{T_{tot}}$.}
	\label{fig:elasto_wct}
\end{figure}

\begin{figure}[t!]
	\centering
	\makebox[\linewidth][l]{\includegraphics[width=1.108\linewidth]{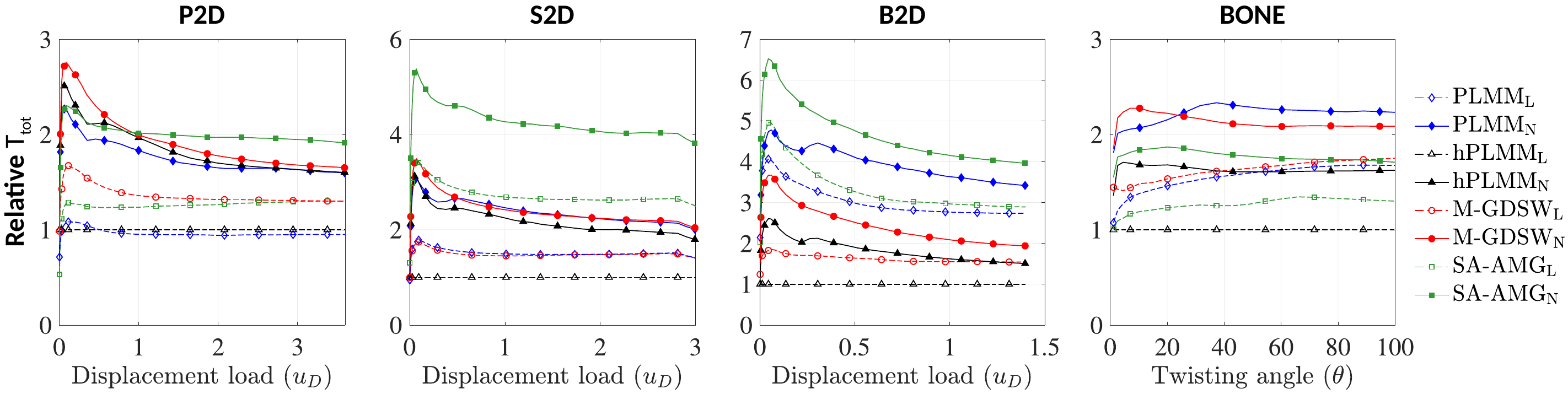}}
	\caption{Relative $\mathrm{T_{tot}}$ for elastoplasticity ($H\!=\!400$~MPa), defined as the cumulative $\mathrm{T_{tot}}$ of each preconditioner divided by that of $\mathrm{hPLMM_L}$.}
	\label{fig:elasto_performance}
\end{figure}

\begin{figure}[b!]\centering
	\captionof{table}{Cumulative $\mathrm{T_{tot}}$ at the end load for elastoplasticity, normalized as in Table~\ref{tab:hyper_ttot}.}
	\label{tab:elasto_ttot}
	{\small\renewcommand{\arraystretch}{1.3}
		\begin{tabular}{ P{1.3cm} | P{1.35cm} | P{1.35cm} | P{1.35cm} | P{1.35cm} | P{1.35cm} | P{1.35cm} | P{1.35cm} | P{1.35cm} | P{1.35cm} | P{1.35cm} | P{1.35cm} |}
			\cline{2-12}
			{} & \multicolumn{2}{c|}{PLMM} & \multicolumn{2}{c|}{hPLMM} & \multicolumn{2}{c|}{C-GDSW} & \multicolumn{2}{c|}{M-GDSW} & \multicolumn{2}{c|}{SA-AMG} & \multirow{2}{*}{cAMG} \\
			\cline{2-11}
			{} & L & N & L & N & L & N & L & N & L & N & \\
			\hline
			\rowcolor[gray]{0.9}\multicolumn{12}{|c|}{$H\!=\!400$~MPa} \\
			\hline
			\multicolumn{1}{|c|}{P2D} & \textbf{1.00} & 1.68 & 1.05 & 1.68 & 2.01 & 2.32 & 1.37 & 1.74 & 1.37 & 2.01 & 4.30 \\
			\hline
			\multicolumn{1}{|c|}{S2D} & 1.39 & 1.98 & \textbf{1.00} & 1.77 & 2.17 & 3.12 & 1.39 & 2.02 & 2.48 & 3.77 & 9.13 \\
			\hline
			\multicolumn{1}{|c|}{B2D} & 2.74 & 3.41 & \textbf{1.00} & 1.50 & 2.96 & 3.01 & 1.55 & 1.93 & 2.90 & 3.96 & 16.32 \\
			\hline
			\multicolumn{1}{|c|}{BONE} & 1.68 & 2.23 & \textbf{1.00} & 1.63 & 2.78 & 3.23 & 1.75 & 2.09 & 1.30 & 1.71 & 3.37 \\
			\hline
			\rowcolor[gray]{0.9}\multicolumn{12}{|c|}{$H\!=\!40$~MPa} \\
			\hline
			\multicolumn{1}{|c|}{P2D} & 1.04 & 3.30 & \textbf{1.00} & 3.93 & 2.15 & 1.91 & 1.47 & 1.44 & 1.45 & 2.28 & 3.94 \\
			\hline
			\multicolumn{1}{|c|}{S2D} & \textbf{1.00} & 2.11 & 1.01 & 2.25 & 2.16 & 1.84 & 1.53 & 1.18 & 1.60 & 2.40 & 6.06 \\
			\hline
			\multicolumn{1}{|c|}{B2D} & 1.52 & 2.65 & \textbf{1.00} & 1.46 & 2.13 & 1.92 & 1.67 & 1.09 & 2.01 & 2.47 & 8.29 \\
			\hline
			\multicolumn{1}{|c|}{BONE} & 1.46 & 2.78 & 1.01 & 1.79 & 2.57 & 2.55 & 2.13 & 1.76 & \textbf{1.00} & 1.55 & 2.38 \\
			\hline
		\end{tabular}
	}
\end{figure}

\subsection{Elastoplasticity} \label{sec:res_elasto}

We next focus on elastoplasticity with hardening modulus $H\!=\!400$~MPa and report the results for $H\!=\!40$~MPa in~\ref{sec:appendix_c}. Fig.~\ref{fig:elasto_sol} depicts the displacement magnitude, von Mises stress, and yielding zones (i.e., $\alpha\!>\!0$) at large loads. As in hyperelasticity (Section~\ref{sec:res_hyper}), stresses concentrate near the geometric constrictions, so yielding initiates there. At the loads shown, yielding has spread well beyond the constrictions and into the surrounding grain grids.

Fig.~\ref{fig:elasto_gmres} shows the number of Newton iterations per load step and the number of GMRES iterations in the first linear solve of each step. We see that Newton converges in 4 or 5 iterations for most load steps, without the spikes observed in hyperelasticity (Fig.~\ref{fig:hyper_gmres}). $\mathrm{hPLMM_N}$ again exhibits the fewest GMRES iterations on the 2D domains, staying near 15 for most load steps. By comparison, $\mathrm{PLMM_N}$, $\mathrm{M\text{-}GDSW_N}$, and $\mathrm{SA\text{-}AMG_N}$ need about 2.8, 2.0, and 4.6 times as many iterations, respectively. On BONE, these factors are 2.2, 0.9, and 2.0. $\mathrm{PLMM_N}$ and $\mathrm{hPLMM_N}$ also exhibit a brief peak at early loads (e.g., 42 iterations for $\mathrm{hPLMM_N}$ on B2D). We attribute this peak to $\mathrm{M_L}$, which is rebuilt at the second Newton iteration of each load step (Section~\ref{sec:nonlinear_strategy}), whereas the GMRES iterations plotted are those of the first. Indeed, rebuilding $\mathrm{M_L}$ at every Newton iteration removes the peak but does not lower $\mathrm{T_{tot}}$ (tested, not shown).

A second, and more surprising, result is that the L variants of the preconditioners need nearly as few GMRES iterations as their N counterparts. This holds even after yielding has spread far beyond the geometric constrictions (Fig.~\ref{fig:elasto_sol}). On average over all load steps, $\mathrm{PLMM_L}$ and $\mathrm{SA\text{-}AMG_L}$ need practically no more iterations than their N counterparts, while $\mathrm{hPLMM_L}$ and $\mathrm{M\text{-}GDSW_L}$ need up to 23\% more. Even at the final load step, the ratio of L to N iterations stays below 1.6. By comparison, this ratio reaches 19 in hyperelasticity (Section~\ref{sec:res_hyper}).

Figs.~\ref{fig:elasto_wct} and~\ref{fig:elasto_performance} compare the WCTs, similar to Figs.~\ref{fig:hyper_wct} and~\ref{fig:hyper_performance} for hyperelasticity. This time, $\mathrm{hPLMM_L}$ is the fastest preconditioner on all domains except P2D, where $\mathrm{PLMM_L}$ beats it by a 5\% margin (Table~\ref{tab:elasto_ttot}). On average across all domains, $\mathrm{PLMM_L}$, $\mathrm{M\text{-}GDSW_L}$, and $\mathrm{SA\text{-}AMG_L}$ take about 1.7, 1.5, and 2.0 times as long as $\mathrm{hPLMM_L}$, respectively. The N variants cost 1.0 to 1.8 times as much as their L counterparts. For $H\!=\!40$~MPa, $\mathrm{hPLMM_L}$ again proves to be the fastest or tied for the fastest on all four domains (Table~\ref{tab:elasto_ttot} and~\ref{sec:appendix_c}).

Fig.~\ref{fig:elasto_wct} also shows the breakdown of $\mathrm{T_{tot}}$. Since the L variants build their preconditioners only once, $\mathrm{T_{sol}}$ makes up at least 97\% of $\mathrm{T_{tot}}$. Their ranking thus depends on the number of GMRES iterations and the cost per iteration. On BONE, $\mathrm{M\text{-}GDSW_L}$ requires 1.2 times as many iterations as $\mathrm{hPLMM_L}$ but takes 1.8 times as long, because its dilated subdomains make $\mathrm{M_L}$ more expensive to apply. In the N variants, the rebuilds make up 15\% to 38\% of $\mathrm{T_{tot}}$ in $\mathrm{PLMM_N}$, 44\% to 58\% in $\mathrm{hPLMM_N}$, 31\% to 38\% in $\mathrm{M\text{-}GDSW_N}$, and 14\% to 21\% in $\mathrm{SA\text{-}AMG_N}$. However, they save at most 18\% of the total GMRES iterations, which does not offset their cost. Likewise, rebuilding $\mathrm{M_L}$ at every Newton iteration (tested on B2D and BONE) saves 3\% to 29\% of the total GMRES iterations of $\mathrm{PLMM_L}$ and $\mathrm{hPLMM_L}$ but increases their $\mathrm{T_{tot}}$ by a factor of 1.5 to 1.9. Therefore, neither $\mathrm{M_G}$ nor $\mathrm{M_L}$ needs to be rebuilt for $H\!=\!400$~MPa.

We attribute the robustness of the L variants to how yielding alters the stiffness matrix $\hat{\mathrm{A}}$. In small-strain elastoplasticity, the geometry is fixed, and the volumetric stiffness remains elastic because $J_2$ flow is deviatoric. Yielding lowers the tangent stiffness most strongly along the plastic flow, to about 20\% of its elastic value (Section~\ref{subsec:discretization}). In all other directions, the solid largely retains its elastic stiffness. Since the basis vectors of $\mathrm{M_G}$ were built from this stiffness, they still capture the deformation of the solid well. The linear-elastic $\mathrm{M_G}$ thus remains effective even after significant plastic yielding has occurred. The same holds for $H\!=\!40$~MPa, where the tangent stiffness along the plastic flow drops to 2\% of its elastic value (\ref{sec:appendix_c}). By contrast, large deformations in hyperelasticity alter $\hat{\mathrm{A}}$ in all directions, through both the changing geometry and the stiff volumetric response of the nearly incompressible solid. The robustness in elastoplasticity does not seem to depend on the decomposition (Section~\ref{sec:disc_hplmm}), since $\mathrm{M\text{-}GDSW_L}$ degrades about as slowly as $\mathrm{hPLMM_L}$. The number of GMRES iterations, however, does. Similar to hyperelasticity, hPLMM needs the fewest iterations on the 2D domains, which we attribute to its watershed decomposition and to mortar nodes that allow the interfaces to rotate and bend. On BONE, the METIS decomposition resembles watershed (Fig.~\ref{fig:decompositions}), which likely explains the near tie in iterations between hPLMM and M-GDSW (Section~\ref{sec:res_hyper}).

\section{Discussion} \label{sec:discussion}

\subsection{Updating the coarse preconditioner} \label{sec:disc_recommend}

Section~\ref{sec:results} revealed that the best strategy for updating the preconditioner depends on the problem. In elastoplasticity, $\mathrm{hPLMM_L}$, which builds $\mathrm{M_G}$ and $\mathrm{M_L}$ only once, at zero load, is faster than $\mathrm{hPLMM_N}$ on all four domains (i.e., by 33\% to 44\% for $H\!=\!400$~MPa and 32\% to 75\% for $H\!=\!40$~MPa). This is because the rebuilds cost more time than they save. In hyperelasticity, where both variants rebuild $\mathrm{M_L}$ at every load step, the outcome depends on Poisson's ratio. For $\nu\!=\!0.49$, the GMRES iterations of $\mathrm{hPLMM_L}$ grow so rapidly with loading that $\mathrm{hPLMM_L}$ ends up taking 1.1 (S2D) to 5.2 (B2D) times as long as $\mathrm{hPLMM_N}$. For $\nu\!=\!0.4$, the faster of the two varies with the domain (Table~\ref{tab:hyper_ttot}). Since the best strategy is not known in advance, a natural question is whether a criterion can decide, at runtime, when to rebuild $\mathrm{M_G}$ in $\mathrm{hPLMM_L}$. We note that $\mathrm{M_L}$ must then be rebuilt too, because we find that performance degrades otherwise.

We propose to rebuild $\mathrm{M_G}$ at load step $j\!+\!1$ once the time lost to its degradation exceeds the rebuild cost:
\begin{equation} \label{eq:rebuild}
	\sum_{i=j_0}^{j} e_i \geq \mathrm{T_{bld}}, \qquad e_i = \mathrm{T}_{\mathrm{sol},i}\, \max\left(0,\, 1-\frac{n_{j_0}}{n_i}\right),
\end{equation}
where $j_0$ is the last load step at which $\mathrm{M_G}$ was built. $\mathrm{T_{bld}}$ is the rebuild cost (i.e., $\mathrm{T_{M_G}}$ in hyperelasticity, where $\mathrm{M_L}$ is rebuilt at every load step by default, and $\mathrm{T_{M_G}}\!+\!\mathrm{T_{M_L}}$ in elastoplasticity), $n_i$ is the number of GMRES iterations at the first Newton iteration of step $i$, and $\mathrm{T}_{\mathrm{sol},i}$ is the $\mathrm{T_{sol}}$ of step $i$. Each $e_i$ estimates the GMRES time that a freshly rebuilt $\mathrm{M_G}$, needing $n_{j_0}$ iterations, would save. All these quantities are measurable at runtime, with no need for a reference simulation. Eq.~\ref{eq:rebuild} is the break-even rule of Karlin et al.~\cite{karlin1988competitive} for trading a recurring cost against a one-time cost. Had $e_i$ been exact, the rule would be guaranteed never to cost more than twice the best rebuild schedule chosen with knowledge of the entire run~\cite{karlin1988competitive}. If the time lost grows linearly at a rate $s$ per load step, rebuilding every $k$ steps costs $\mathrm{T_{bld}}/k+sk/2$ on average. The minimum occurs at $k^\ast\!=\!\sqrt{2\mathrm{T_{bld}}/s}$, precisely when the criterion is first met.

\begin{figure}[t!]\centering
	\captionof{table}{Load (displacement in mm, twisting angle in degrees) at the first rebuild of $\mathrm{M_G}$ for hyperelasticity (${\nu\!=\!0.49}$) and elastoplasticity (${H\!=\!400}$~MPa), from the criterion of Eq.~\ref{eq:rebuild} and from the reference (i.e., GMRES iterations of $\mathrm{hPLMM_N}$ in place of $n_{j_0}$ in the same equation).}
	{\small
		\begin{tabular}{ P{3.0cm} | P{1.8cm} | P{1.5cm} | P{1.5cm} | P{1.5cm} | P{1.5cm} |}
			\cline{3-6}
			\multicolumn{2}{c|}{} & P2D & S2D & B2D & BONE \\
			\hline
			\rowcolor[gray]{0.9}\multicolumn{1}{|P{3.0cm}|}{} & Criterion & 1.55 & 1.45 & 0.35 & $20^\circ$ \\
			\rowcolor[gray]{0.9}\multicolumn{1}{|P{3.0cm}|}{\multirow{-2}{*}{Hyperelasticity}} & Reference & 1.75 & 1.45 & 0.35 & $20^\circ$ \\
			\hline
			\multicolumn{1}{|P{3.0cm}|}{} & Criterion & 0.57 & 0.38 & 0.30 & $37^\circ$ \\
			\multicolumn{1}{|P{3.0cm}|}{\multirow{-2}{*}{Elastoplasticity}} & Reference & 1.43 & 1.10 & 0.81 & never \\
			\hline
		\end{tabular}
	}
	\label{tab:rebuild}
\end{figure}

Table~\ref{tab:rebuild} tests the criterion on the $\mathrm{hPLMM_L}$ runs of Section~\ref{sec:results}. Since these runs never update $\mathrm{M_G}$, we use Eq.~\ref{eq:rebuild} to predict the load of the first rebuild. For comparison, Table~\ref{tab:rebuild} also includes a reference that replaces $n_{j_0}$ in Eq.~\ref{eq:rebuild} with the GMRES iterations of $\mathrm{hPLMM_N}$ at the same load, giving the true time lost to an outdated $\mathrm{M_G}$. In hyperelasticity, we see that the criterion triggers at precisely the same load as the reference on S2D, B2D, and BONE, and two load steps earlier on P2D. In elastoplasticity, the criterion is more conservative than the reference. On the 2D domains, it triggers at 35\% to 40\% of the load at which the reference does. On BONE, the criterion triggers, but the reference never does. This is because GMRES iterations grow as loading proceeds, even for a freshly rebuilt $\mathrm{M_G}$ (Fig.~\ref{fig:elasto_gmres}), and Eq.~\ref{eq:rebuild} misinterprets this increase as a degradation of $\mathrm{M_G}$. The increase likely arises because a yielded solid responds to further loading as if it were nearly incompressible. Yielding lowers the solid's shear stiffness along the plastic flow but leaves the bulk modulus elastic, which widens the gap between the two and worsens the conditioning of $\hat{\mathrm{A}}$ (Section~\ref{subsec:discretization}). Indeed, $\mathrm{hPLMM_N}$ needs more GMRES iterations whenever this gap widens, be it by raising $\nu$ from 0.4 to 0.49 in hyperelasticity (\ref{sec:appendix_hyper}) or by lowering $H$ from 400 to 40~MPa in elastoplasticity (\ref{sec:appendix_c}). Overall, the reference calls for an early rebuild in hyperelasticity (within about the first quarter of the loading) but a late one or none in elastoplasticity, consistent with $\mathrm{hPLMM_N}$ and $\mathrm{hPLMM_L}$ being the fastest, respectively.

A cheaper alternative to rebuilding $\mathrm{M_G}$ is to retain $\hat{\mathrm{P}}$ from zero load and, at every load step, recompute only the coarse matrix $\mathrm{A^o}$ from the current $\hat{\mathrm{A}}$ (Eq.~\ref{eq:mg_struct}). This avoids recomputing the basis and correction vectors of $\mathrm{M_G}$. On BONE with $\nu\!=\!0.49$, this closes 88\% of the gap in GMRES iterations between $\mathrm{hPLMM_L}$ and $\mathrm{hPLMM_N}$. However, recomputing $\mathrm{A^o}$ costs about as much per load step as a full rebuild of $\mathrm{M_G}$, so $\mathrm{hPLMM_N}$ remains faster.

In phase-field modeling of fracture, Li and Mehmani~\cite{li2023smooth} found it most efficient to update $\mathrm{M_G}$ whenever a crack crosses a contact interface, recomputing only the basis and correction vectors of the two grain grids straddling the interface. They also found that never updating $\mathrm{M_G}$ was more efficient than rebuilding it at every load step. What fracture has in common with the hyperelasticity and elastoplasticity problems studied here is that $\mathrm{M_G}$ degrades only when errors accumulating near the contact interfaces propagate into the grain grids. Until then, $\mathrm{M_L}$ attenuates these errors. A crack that crosses an interface significantly alters the displacement inside the adjacent grain grids. In hyperelasticity, deformation concentrated at the geometric constrictions spreads into the grain grids with every load step. The same holds in elastoplasticity, except that yielding lowers the stiffness most strongly along the plastic flow, so the $\mathrm{M_G}$ built at zero load degrades more slowly (Section~\ref{sec:res_elasto}). An interesting question is whether this observation would continue to hold for problems in which fracture, finite strain, and plasticity interact with each other.

\subsection{Mortar nodes and decomposition} \label{sec:disc_hplmm}

The coarse space of hPLMM depends on two design choices: the number of mortar nodes per interface ($n_{mor}$) and the decomposition into grain grids, both examined in \ref{sec:appendix_d}. Increasing $n_{mor}$ lowers the GMRES iterations, since $\mathrm{M_G}$ then captures more of the rotation and bending of the interfaces (Section~\ref{sec:res_hyper}). However, the $\mathrm{M_G}$ of hPLMM is more expensive to build, because its prolongation matrix $\hat{\mathrm{P}}$ (Eq.~\ref{eq:mg_struct}) consists of $(n_{mor}\!-\!1)DN^c$ additional basis vectors compared to that of PLMM. Moreover, a larger $n_{mor}$ increases the cost of applying $\mathrm{M_G}$, causing $\mathrm{T_{sol}}$ to reach a minimum at $n_{mor}\!=\!2$ to 4~\cite{khan2025hPLMM}. With $\mathrm{M_G}$ built only once, more mortar nodes also make the GMRES iterations grow faster with loading (Fig.~\ref{fig:plmm_hplmm_comp}). As a result, $\mathrm{T_{tot}}$ improves little, if at all, beyond $n_{mor}\!=\!4$, the value used in Section~\ref{sec:results}.

The domain decomposition, by contrast, seems to affect the efficacy of $\mathrm{M_G}$ but not how fast $\mathrm{M_G}$ degrades as loading progresses. For $\mathrm{PLMM_L}$, decompositions whose cuts do not follow the geometric constrictions need up to 2.4 times as many GMRES iterations as watershed (Fig.~\ref{fig:decomp_comp}). Yet the iterations grow at similar rates with loading, regardless of the decomposition. This is consistent with Section~\ref{sec:res_elasto}, where $\mathrm{M\text{-}GDSW_L}$ degrades about as slowly as $\mathrm{hPLMM_L}$. With hPLMM, the convergence rate would depend less on the decomposition~\cite{khan2025hPLMM}, likely because its mortar nodes capture the larger variation in displacement along interfaces that are away from the constrictions.

\subsection{Fluid-structure interaction} \label{sec:disc_future}

In flow through deformable porous materials, the fluid exerts pressure and viscous stresses on the solid, deforming it in the process, and the solid in turn displaces the no-slip boundary of the fluid. Solving such fluid-structure interaction (FSI) problems at the pore scale is challenging and computationally expensive. At each time step, the fluid and solid problems consist of large linear systems that can be solved either separately in a sequentially iterative fashion or together within a monolithic scheme. Efficient PLMM preconditioners have recently been formulated for Stokes and Navier-Stokes flow in porous microstructures~\cite{mehmani2025multiscale, li2025preconditioning}, and with this work, hPLMM is now available for nonlinear deformation. A natural next step is to combine the two to solve FSI problems in one of two ways.

The first is to combine hPLMM for the solid and PLMM for the fluid within a block-triangular structure, as in~\cite{white2019twostage} for Darcy-scale poromechanics. With the solid unknowns ($s$) and fluid unknowns ($f$) ordered in the following block form, the Jacobian factorizes into a lower and an upper triangular part:
\begin{equation} \label{eq:fsi_lu}
	\hat{\mathrm{A}}=\begin{bmatrix}\hat{\mathrm{A}}_{ss} & \hat{\mathrm{A}}_{sf}\\ \hat{\mathrm{A}}_{fs} & \hat{\mathrm{A}}_{ff}\end{bmatrix}=\underbrace{\begin{bmatrix}\hat{\mathrm{A}}_{ss} & \mathrm{O}\\ \hat{\mathrm{A}}_{fs} & \mathrm{S}_{ff}\end{bmatrix}}_{\mathrm{L}}\underbrace{\begin{bmatrix}\mathrm{I} & \hat{\mathrm{A}}_{ss}^{-1}\hat{\mathrm{A}}_{sf}\\ \mathrm{O} & \mathrm{I}\end{bmatrix}}_{\mathrm{U}},
\end{equation}
where $\mathrm{S}_{ff}=\hat{\mathrm{A}}_{ff}-\hat{\mathrm{A}}_{fs}\hat{\mathrm{A}}_{ss}^{-1}\hat{\mathrm{A}}_{sf}$ is the Schur complement of $\hat{\mathrm{A}}_{ss}$. Preconditioning with $\mathrm{L}$ yields $\mathrm{L}^{-1}\hat{\mathrm{A}}=\mathrm{U}$, whose eigenvalues all equal one. Thus, GMRES converges in at most two iterations, because the minimal polynomial of $\mathrm{U}$ has degree two (i.e., $(\mathrm{U}-\mathrm{I})^2\!=\!\mathrm{O}$)~\cite{murphy2000note, trefethen1997numerical}. A preconditioner $\mathrm{M}^{-1}$ can then be formulated by approximating $\mathrm{L}^{-1}$. This can be done by replacing $\hat{\mathrm{A}}_{ss}^{-1}$ with the solid hPLMM herein ($\mathrm{M}_s^{-1}$) and $\mathrm{S}_{ff}^{-1}$ with the fluid PLMM of~\cite{mehmani2025multiscale, li2025preconditioning} ($\smash{\mathrm{M}_f^{-1}}$). Since $\smash{\mathrm{S}_{ff}}$ cannot be explicitly computed due to the presence of $\smash{\hat{\mathrm{A}}_{ss}^{-1}}$ in its formula, it must be approximated, for which different approaches exist~\cite{white2019twostage}. $\mathrm{M}_f$ can then be built from this approximation instead of the fluid block $\hat{\mathrm{A}}_{ff}$.

The second way is to build a single hPLMM preconditioner for the coupled system, whose basis vectors come from solving local FSI problems. Concretely, a unit displacement imposed at a mortar node of a contact interface deforms the sandwiching grain grids and drives flow in the surrounding fluid. Similarly, a unit pressure imposed at the interface between two subdomains of the void space~\cite{mehmani2025multiscale} drives flow in both subdomains and deforms the surrounding grain grids. This way, the coupling enters the coarse space of $\mathrm{M_G}$ directly, obviating the need to approximate $\mathrm{S}_{ff}$ as in the first approach. Implementing and testing both of the outlined approaches are left for future work.

\section{Conclusions} \label{sec:conclusion}

We extended the hPLMM preconditioner to finite-strain hyperelasticity and small-strain elastoplasticity in porous microstructures, with its coarse preconditioner $\mathrm{M_G}$ either built once at zero load ($\mathrm{hPLMM_L}$) or rebuilt at every load step ($\mathrm{hPLMM_N}$). We benchmarked both strategies against SA-AMG, cAMG, and GDSW on four 2D and 3D microstructures and found that the best strategy depends on the problem. In nearly incompressible hyperelasticity, $\mathrm{hPLMM_N}$ was the fastest preconditioner on all four domains, whereas $\mathrm{M\text{-}GDSW_N}$ and $\mathrm{SA\text{-}AMG_N}$ took about 1.6 and 4.7 times as long on average. $\mathrm{hPLMM_L}$ degraded with loading and ended up taking 1.1 to 5.2 times as long as $\mathrm{hPLMM_N}$. In elastoplasticity, by contrast, $\mathrm{hPLMM_L}$ was the fastest or tied for the fastest on all four domains at both hardening moduli, and the rebuilds of $\mathrm{M_G}$ and $\mathrm{M_L}$ in $\mathrm{hPLMM_N}$ cost more time than they saved.

Large deformations of a nearly incompressible solid change the tangent stiffness in all directions, whereas yielding lowers the stiffness mainly along the plastic flow direction. Thus, the linear-elastic $\mathrm{M_G}$ and $\mathrm{M_L}$ remain effective only in elastoplasticity. In both problems, hPLMM needed the fewest GMRES iterations on all four domains, except on the 3D BONE domain in elastoplasticity, where M-GDSW needed 10\% to 31\% fewer. We attribute this primarily to the watershed decomposition, which places the contact interfaces at the geometric constrictions, where the deformation concentrates and the smoother removes the errors that $\mathrm{M_G}$ leaves behind. The mortar nodes further let these interfaces rotate and bend. We also proposed a runtime criterion for rebuilding $\mathrm{M_G}$, which closely matched a reference in hyperelasticity and was more conservative in elastoplasticity. Finally, we discussed the roles of the mortar nodes and the decomposition and outlined extensions toward fluid-structure interaction problems.

\section*{Acknowledgments}
This material is based upon work supported by the National Science Foundation under Grant No. CMMI-2145222. We acknowledge the Institute for Computational and Data Sciences (ICDS) at Penn State University for access to computational resources.

\appendix
\setcounter{figure}{0}
\setcounter{table}{0}
\counterwithin*{figure}{section}
\counterwithin*{table}{section}
\section{Validating the fine-grid solver} \label{sec:appendix_a}

\begin{figure}[t!]
	\centering
	\includegraphics[width=\linewidth]{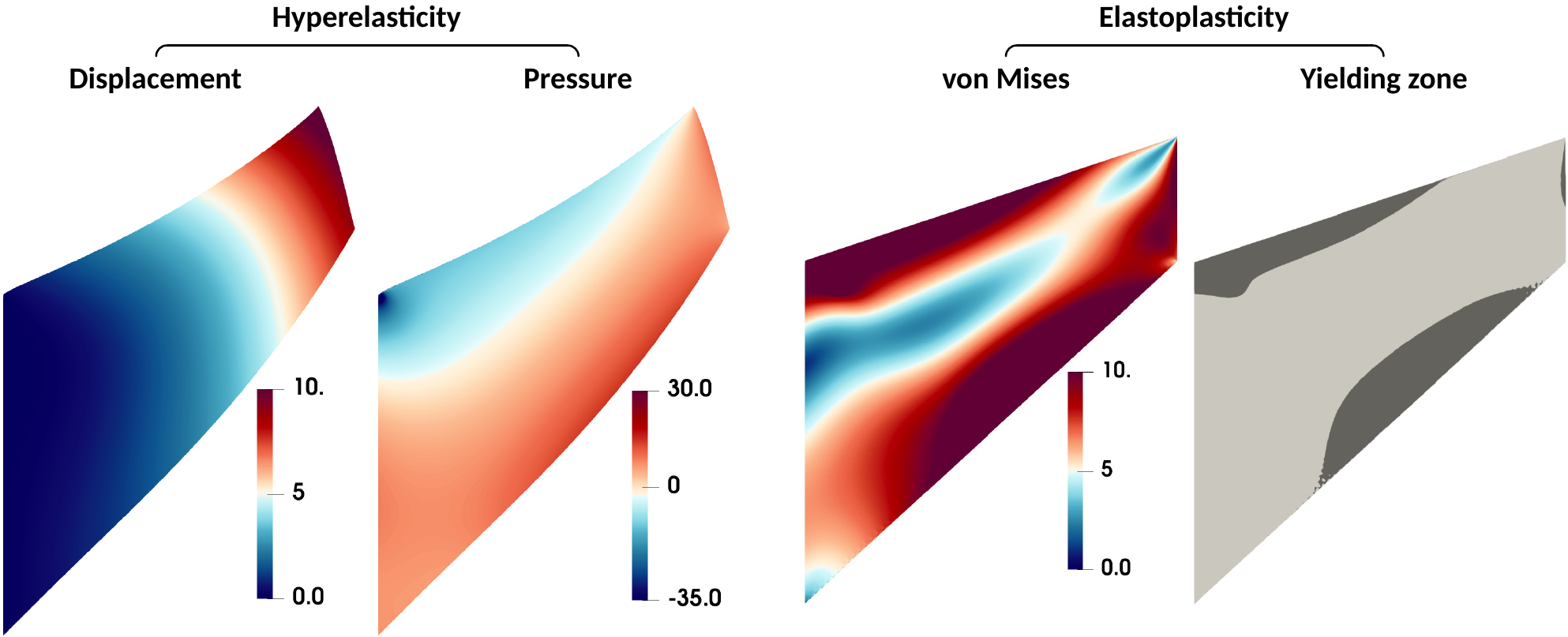}
	\caption{Solution fields of Cook's membrane. Left: displacement magnitude (mm) and pressure (MPa) for hyperelasticity, shown on the deformed configuration. Right: von Mises stress (MPa) and yielding zone (dark gray) for elastoplasticity.}
	\label{fig:benchmark_sol}
	\vspace{\floatsep}
	\includegraphics[width=0.758\linewidth]{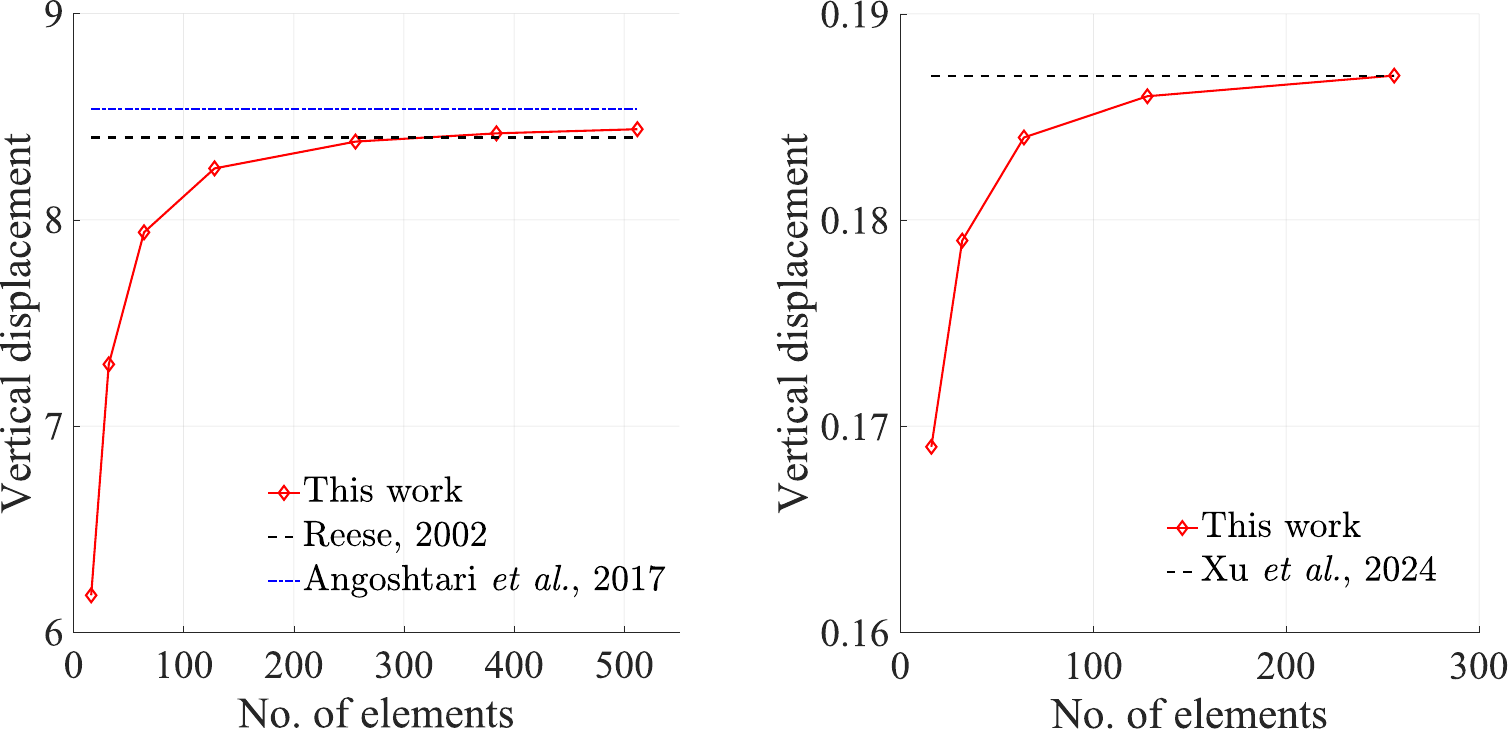}
	\caption{Mesh refinement study of Cook's membrane for hyperelasticity (left) and elastoplasticity (right). Each panel plots the vertical displacement (mm) of the top-right corner (Fig.~\ref{fig:benchmark_sol}) against the number of elements along the horizontal direction.}
	\label{fig:bench_tip_displ}
\end{figure}

We validate our fine-grid solver (Section~\ref{subsec:discretization}) on Cook's membrane, a classical benchmark for both hyperelasticity and elastoplasticity. The domain is a tapered panel with corners at $(0,0)$, $(48,44)$, $(48,60)$, and $(0,44)$~mm, ordered in the counterclockwise direction (Fig.~\ref{fig:benchmark_sol}). The left edge ($x\!=\!0$) is clamped, and the right edge ($x\!=\!48$~mm) is subjected to a uniform vertical traction. The top and bottom edges are traction-free. Both tests assume plane strain.

For hyperelasticity, we use the Mooney-Rivlin model with $C_1\!=\!C_2\!=\!20.0485$~MPa and $\kappa\!=\!400{,}889.8$~MPa. These constants give an initial shear modulus of $\mu\!=\!2(C_1\!+\!C_2)\!=\!80.194$~MPa and a Poisson's ratio of $\nu\!=\!(3\kappa\!-\!2\mu)/(6\kappa\!+\!2\mu)\!=\!0.4999$, so the material is nearly incompressible. The right edge is subjected to a nominal traction (i.e., force per unit reference area) of $\bs{T}_N\!=\!(0,8)$~MPa. For elastoplasticity, we follow the setup of~\cite{xu2024stabilization} and use $J_2$ (von Mises) plasticity with $E\!=\!10^4$~MPa, $\nu\!=\!0.2$, $\sigma_Y\!=\!10$~MPa, and $H\!=\!0$ (i.e., perfect plasticity). The traction on the right edge, $\bs{t}_N\!=\!(0,4)$~MPa, is large enough to cause yielding but stays below the limit load.

Fig.~\ref{fig:benchmark_sol} shows the displacement magnitude and pressure for hyperelasticity, and the von Mises stress and yielding zone (i.e., plastically deformed elements) for elastoplasticity. We define the pressure as $\mathrm{tr}\,\bs{\sigma}/3$, where the Cauchy stress is $\bs{\sigma}\!=\!J^{-1}\bs{P}\bs{F}^\top$. To demonstrate convergence and validate the solver, we refine the mesh and track the vertical displacement of the top-right corner, $(48,60)$~mm (Fig.~\ref{fig:bench_tip_displ}).
It converges to about 8.4~mm for hyperelasticity and 0.19~mm for elastoplasticity, within 1.5\% of the values reported by~\cite{reese2002equivalence, angoshtari2017compatible} and~\cite{xu2024stabilization}, respectively.

\section{Smoother-only preconditioning and hyperelasticity with $\nu\!=\!0.4$} \label{sec:appendix_hyper}

This appendix summarizes two sets of complementary results for hyperelasticity. First, we justify ruling out the smoother, $\mathrm{M_L}$, as a standalone preconditioner by inspecting its GMRES convergence for the nearly incompressible material ($\nu\!=\!0.49$) of Section~\ref{sec:res_hyper}. Second, we compare the preconditioners for a compressible material ($\nu\!=\!0.4$).

\begin{figure}[t!]
	\centering
	\makebox[\linewidth][c]{\includegraphics[width=1.073\linewidth]{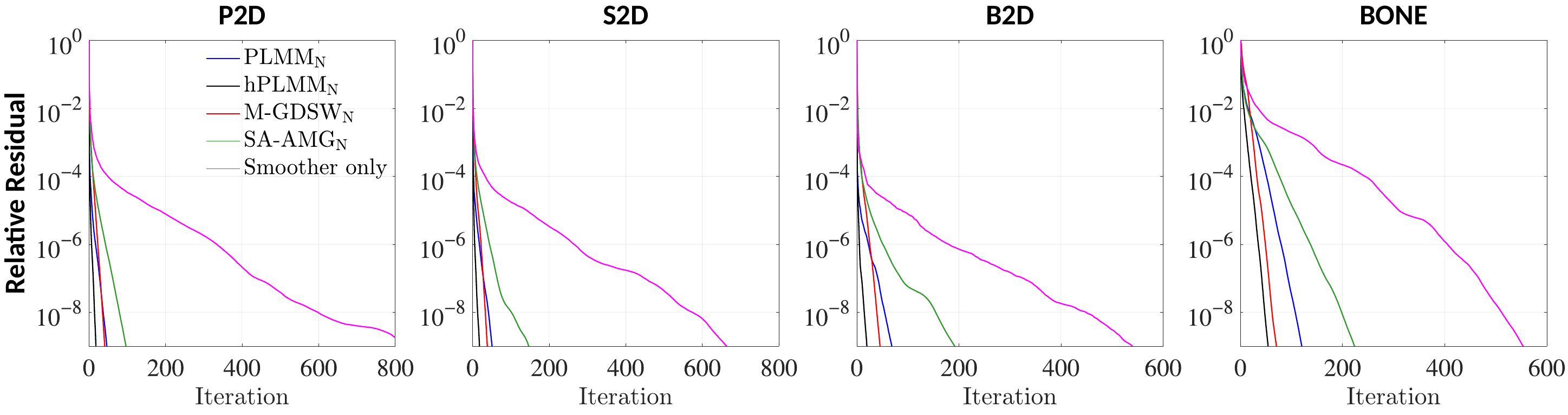}}
	\caption{Relative residual versus GMRES iterations for hyperelasticity ($\nu\!=\!0.49$), including the smoother only (magenta, capped at 800), at the first Newton iteration of one load step. The loads are $u_D\!=\!1.15$, 2.05, and 5.58~mm for P2D, S2D, and B2D, and $\theta\!=\!66^{\circ}$ for BONE.}
	\label{fig:appendix_hyper_conv}
\end{figure}

Fig.~\ref{fig:appendix_hyper_conv} compares the GMRES convergence of the N variants to that of a smoother-only preconditioner (i.e., $\mathrm{M_L}$ without $\mathrm{M_G}$) in the first linear solve of one load step. Removing $\mathrm{M_G}$ from $\mathrm{hPLMM_N}$ increases the GMRES iterations by a factor of over 40 on P2D, 33 on S2D, 26 on B2D, and 10 on BONE. We see the residual drop rapidly at first, as $\mathrm{M_L}$ removes the high-frequency errors, and then slowly, since the low-frequency errors persist. This slowdown grows with the number of grain grids across the domain, $(N^g)^{1/D}$, which is about 29, 22, 8, and 6 for P2D, S2D, B2D, and BONE (Table~\ref{tab:decompositions}). This is because $\mathrm{M_L}$ only couples neighboring grain grids at each iteration, whereas $\mathrm{M_G}$ couples all of them at once. Hence, $\mathrm{M_G}$ is essential, and we exclude the smoother-only preconditioner from Section~\ref{sec:results}.

\begin{figure}[t!]
	\centering
	\makebox[\linewidth][l]{\includegraphics[width=1.101\linewidth]{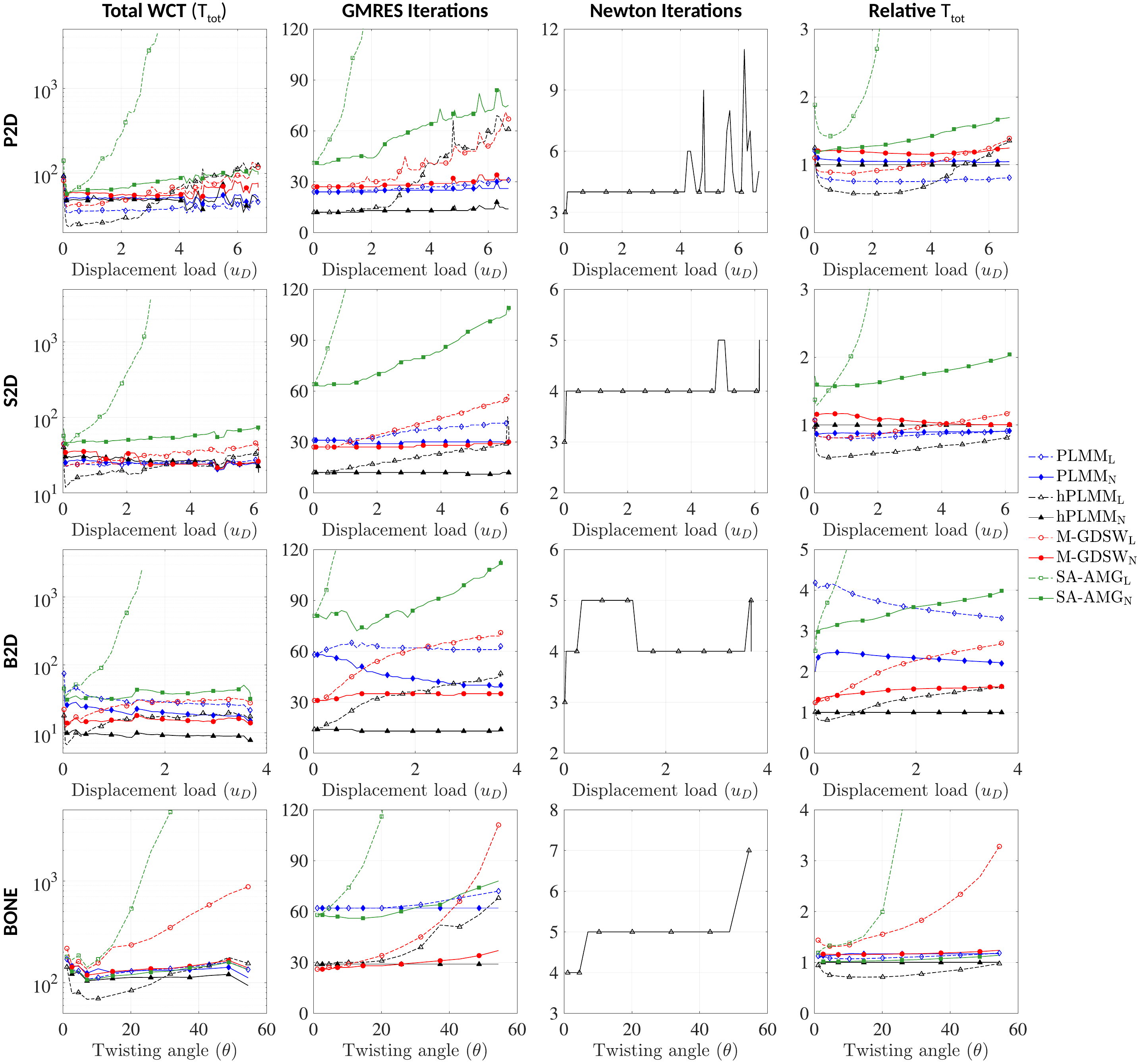}}
	\caption{WCTs and iterations for hyperelasticity ($\nu\!=\!0.4$). From left to right, $\mathrm{T_{tot}}$ (s) per Newton iteration, GMRES iterations at the first Newton iteration of each load step, Newton iterations per load step, and the cumulative $\mathrm{T_{tot}}$ of each preconditioner divided by that of $\mathrm{hPLMM_N}$.}
	\label{fig:appendix_hyper_performance}
\end{figure}

We next turn to $\nu\!=\!0.4$. Fig.~\ref{fig:appendix_hyper_performance} shows the iterations and WCTs, analogous to Figs.~\ref{fig:hyper_gmres}--\ref{fig:hyper_performance}. Newton converges practically identically with all preconditioners, in 4 or 5 iterations for most load steps, apart from a few spikes (up to 11 on P2D). Every preconditioner needs 31\% to 73\% fewer GMRES iterations on average than for $\nu\!=\!0.49$ at the same loads. This is expected, since $\kappa/\mu$ drops from about 50 to 5 (Section~\ref{sec:prob_set}), which narrows the stiffness gap between volumetric and deviatoric modes, a source of ill-conditioning (Section~\ref{subsec:discretization}). As in Section~\ref{sec:res_hyper}, $\mathrm{hPLMM_N}$ needs the fewest GMRES iterations on all four domains (tied with $\mathrm{M\text{-}GDSW_N}$ on BONE). On the 2D domains, this number stays near 13, whereas $\mathrm{PLMM_N}$, $\mathrm{M\text{-}GDSW_N}$, and $\mathrm{SA\text{-}AMG_N}$ need about 2.6, 2.4, and 6.0 times as many iterations, respectively. On BONE, $\mathrm{PLMM_N}$ and $\mathrm{SA\text{-}AMG_N}$ both need 2.1 times as many iterations as $\mathrm{hPLMM_N}$.

The L variants again degrade with loading, but $\mathrm{M\text{-}GDSW_L}$ does so much more slowly than for $\nu\!=\!0.49$. At equal loads, it needs at most 2.0 times the iterations of $\mathrm{M\text{-}GDSW_N}$, versus 5.0 to 19 times for $\nu\!=\!0.49$. $\mathrm{hPLMM_L}$ also degrades more slowly on P2D and BONE (e.g., 2.3 versus 6.6 times on BONE). Since the two cases differ only in $\kappa$, we attribute this difference primarily to near-incompressibility. The basis vectors of $\mathrm{M_G}$ in the L variants nearly conserve volume in the undeformed geometry but not in the deformed one, and a large $\kappa$ penalizes this volume change heavily, especially at the strongly stretched constrictions. With a 10 times smaller $\kappa$, the penalty is significantly milder.

Focusing on the relative $\mathrm{T_{tot}}$ (rightmost column of Fig.~\ref{fig:appendix_hyper_performance}), $\mathrm{hPLMM_N}$ outperforms $\mathrm{M\text{-}GDSW_N}$ and $\mathrm{SA\text{-}AMG_N}$ on all four domains (nearly tied with $\mathrm{M\text{-}GDSW_N}$ on S2D), which take about 1.3 and 2.2 times as long on average, respectively. The L variants save the time of rebuilding $\mathrm{M_G}$ at every load step but lose time to their extra GMRES iterations. Which effect prevails depends on the domain. $\mathrm{hPLMM_L}$ takes 0.85 (S2D) to 1.7 (B2D) times as long as $\mathrm{hPLMM_N}$, and $\mathrm{PLMM_L}$ takes 0.81 (P2D) to 3.3 (B2D) times as long. By contrast, $\mathrm{hPLMM_N}$ is never more than 24\% slower than the fastest preconditioner (Table~\ref{tab:hyper_ttot}), which makes it the most reliable choice for both Poisson's ratios.

\section{Elastoplasticity with $H\!=\!40$~MPa} \label{sec:appendix_c}

\begin{figure}[t!]
	\centering
	\makebox[\linewidth][l]{\includegraphics[width=1.101\linewidth]{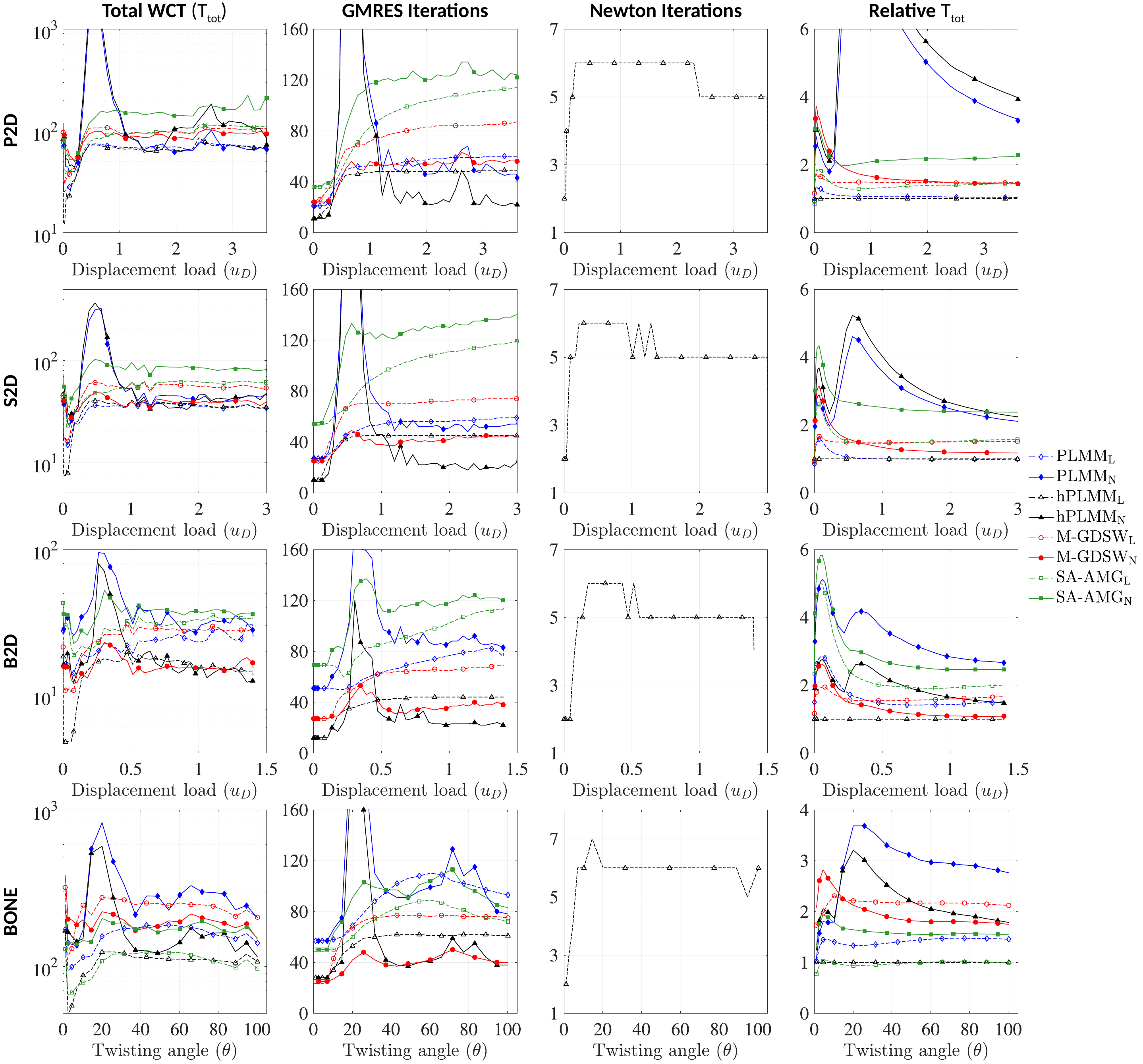}}
	\caption{WCTs and iterations for elastoplasticity ($H\!=\!40$~MPa). From left to right, $\mathrm{T_{tot}}$ (s) per Newton iteration, GMRES iterations at the first Newton iteration of each load step, Newton iterations per load step, and the cumulative $\mathrm{T_{tot}}$ of each preconditioner divided by that of $\mathrm{hPLMM_L}$.}
	\label{fig:appendix_plastic_performance}
\end{figure}

This appendix reports the results for a smaller hardening modulus ($H\!=\!40$~MPa), complementing those for $H\!=\!400$~MPa presented in Section~\ref{sec:res_elasto}. Here, yielding lowers the tangent stiffness along the plastic flow direction to 2\% of the elastic value, instead of 20\% (Section~\ref{sec:prob_set}). Fig.~\ref{fig:appendix_plastic_performance} shows the iterations and WCTs for each domain, analogous to Fig.~\ref{fig:appendix_hyper_performance}. Newton converges identically with all preconditioners, in 5 or 6 iterations for most load steps.

We observe that every preconditioner needs more GMRES iterations compared to $H\!=\!400$~MPa (up to 2.7 times on average). Similar to Section~\ref{sec:res_elasto}, $\mathrm{hPLMM_N}$ and $\mathrm{PLMM_N}$ exhibit a peak at early loads. This peak is caused by $\mathrm{M_L}$, which is rebuilt at the second Newton iteration of each load step. Since the GMRES iterations plotted belong to the first Newton iteration of each load step, the smoother lags one load step behind $\mathrm{M_G}$. Compared to $H\!=\!400$~MPa, the peak is more pronounced here (e.g., 560 iterations for $\mathrm{hPLMM_N}$ on P2D). Once again, rebuilding $\mathrm{M_L}$ at every Newton iteration removes the peak, but the N variants remain slower than their L counterparts (tested for PLMM, not shown). Past the peak, $\mathrm{hPLMM_N}$ requires the fewest GMRES iterations on the 2D domains. The L variants exhibit no such peak, and their iterations level off once yielding has spread through the solid. By the final load step, $\mathrm{hPLMM_L}$ requires 1.6 to 2.2 times as many GMRES iterations as $\mathrm{hPLMM_N}$, versus at most 1.5 times for $H\!=\!400$~MPa.

Focusing next on the relative $\mathrm{T_{tot}}$ (rightmost column of Fig.~\ref{fig:appendix_plastic_performance}), $\mathrm{hPLMM_L}$ is again the fastest or tied for the fastest on all four domains. On average, $\mathrm{PLMM_L}$, $\mathrm{M\text{-}GDSW_L}$, and $\mathrm{SA\text{-}AMG_L}$ take 1.3, 1.7, and 1.5 times as long, respectively. Similar to $H\!=\!400$~MPa, rebuilding does not pay off for PLMM, hPLMM, and SA-AMG, whose N variants take 1.2 to 3.9 times as long as their L counterparts. The exception is GDSW, where rebuilding makes $\mathrm{M\text{-}GDSW_N}$ up to 35\% cheaper than $\mathrm{M\text{-}GDSW_L}$, yet still 1.1 to 1.7 times as expensive as $\mathrm{hPLMM_L}$. Thus, $\mathrm{hPLMM_L}$ remains the preferred preconditioner for elastoplasticity at both hardening moduli considered.

\section{Impact of mortar nodes and decomposition} \label{sec:appendix_d}

\begin{figure}[t!]
	\centering
	\includegraphics[width=\linewidth]{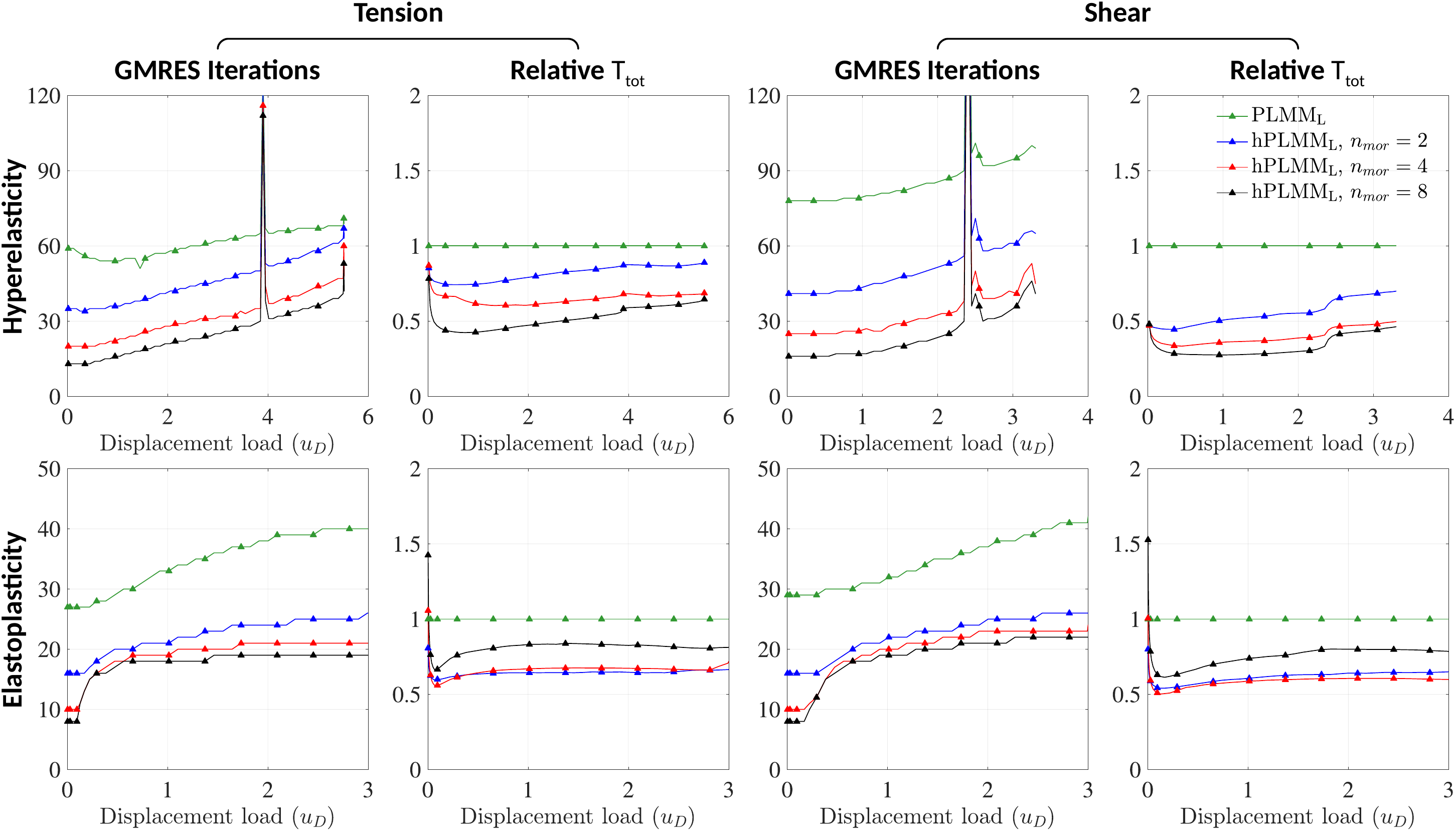}
	\caption{GMRES iterations and relative $\mathrm{T_{tot}}$ of $\mathrm{PLMM_L}$ and $\mathrm{hPLMM_L}$ on S2D for hyperelasticity (${\nu\!=\!0.49}$) and elastoplasticity (${H\!=\!400}$~MPa). From left to right, GMRES iterations at the first Newton iteration of each load step and the cumulative $\mathrm{T_{tot}}$ of each preconditioner divided by that of $\mathrm{PLMM_L}$, under tension and then under shear. $\mathrm{PLMM_L}$ is $\mathrm{hPLMM_L}$ with $n_{mor}\!=\!1$. The isolated spikes (clipped) occur with all preconditioners.}
	\label{fig:plmm_hplmm_comp}
\end{figure}

This appendix examines how the number of mortar nodes per interface ($n_{mor}$) and the decomposition of the domain affect the performance of hPLMM in hyperelasticity ($\nu\!=\!0.49$) and elastoplasticity ($H\!=\!400$~MPa), with $\mathrm{M_G}$ built only once, at zero load. Recall that hPLMM reduces to PLMM for $n_{mor}\!=\!1$. Fig.~\ref{fig:plmm_hplmm_comp} compares $\mathrm{PLMM_L}$ to $\mathrm{hPLMM_L}$ with $n_{mor}\!=\!2$, 4, and 8 on S2D under tension and shear.\footnote{Under shear, the top boundary is displaced by $\bs{u}\!=\!(u_D,0)$ instead of $(0,u_D)$ for tension in Section~\ref{sec:prob_set}.} We see that the more mortar nodes are used, the fewer GMRES iterations are needed (e.g., 52\% to 71\% fewer than $\mathrm{PLMM_L}$ on average for $n_{mor}\!=\!8$). However, this advantage shrinks at later loads. In hyperelasticity under tension, for example, the GMRES iterations increase by a factor of 3.2 from the first to the last load step for $n_{mor}\!=\!8$, compared to 1.2 for $\mathrm{PLMM_L}$. Moreover, every additional mortar node per interface makes $\mathrm{M_G}$ more expensive to build and apply. As a result, $\mathrm{T_{tot}}$ improves little, if at all, beyond $n_{mor}\!=\!4$, which is within 8\% of the fastest choice in all four cases. This is why we use $n_{mor}\!=\!4$ in Section~\ref{sec:results}.

\begin{figure}[t!]
	\centering
	\includegraphics[width=\linewidth]{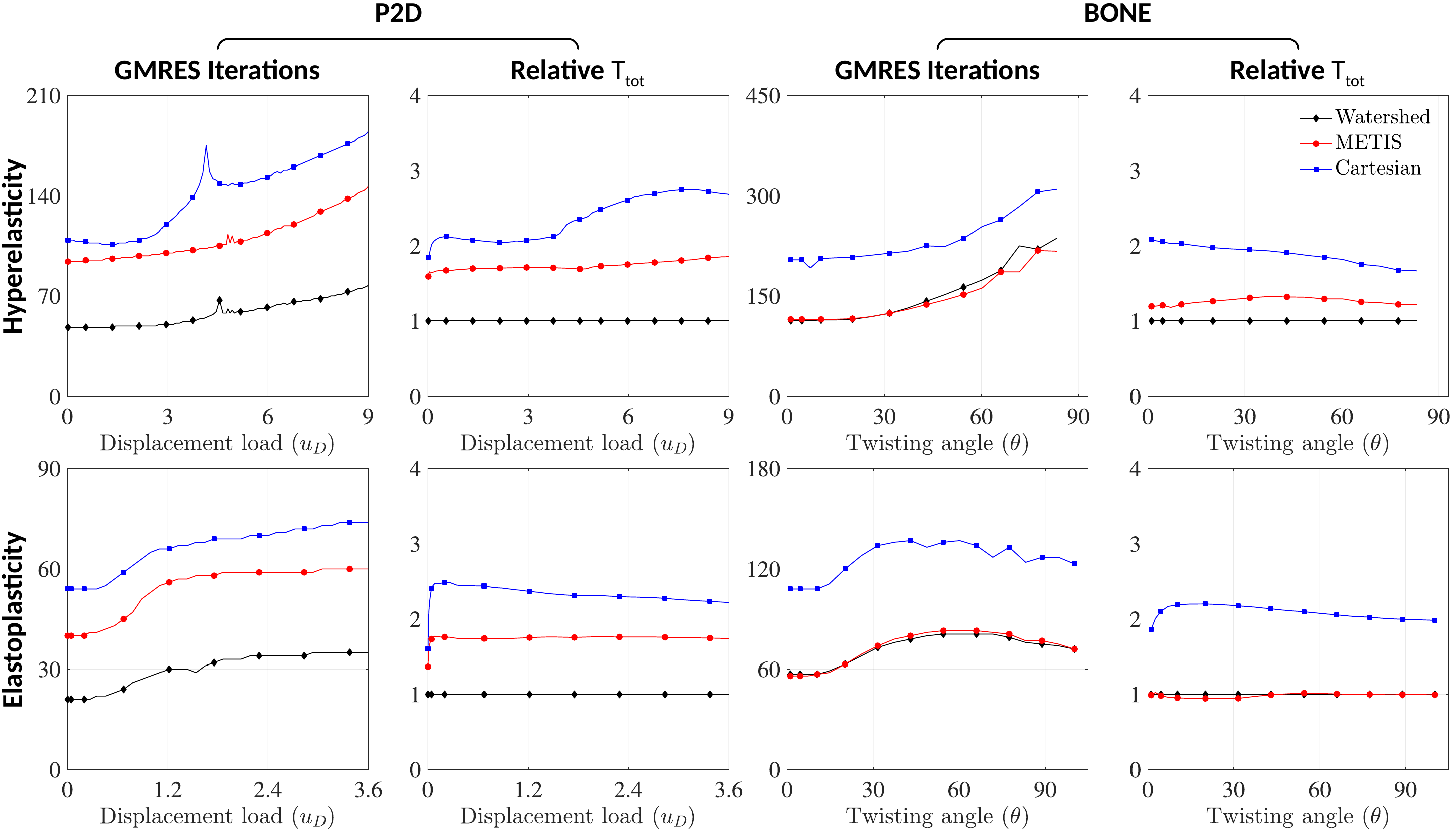}
	\caption{GMRES iterations and relative $\mathrm{T_{tot}}$ of $\mathrm{PLMM_L}$ constructed with the watershed, METIS, and Cartesian decompositions for hyperelasticity (${\nu\!=\!0.49}$) and elastoplasticity (${H\!=\!400}$~MPa). From left to right, GMRES iterations at the first Newton iteration of each load step and the cumulative $\mathrm{T_{tot}}$ divided by that of the watershed decomposition. Results are shown for the P2D and BONE domains.}
	\label{fig:decomp_comp}
\end{figure}

Fig.~\ref{fig:decomp_comp} compares the watershed, METIS, and Cartesian decompositions (Fig.~\ref{fig:decompositions}) used to construct $\mathrm{PLMM_L}$ on P2D and BONE. On P2D, METIS and Cartesian need 1.8 to 2.4 times as many GMRES iterations as watershed, because their cuts do not follow the geometric constrictions. On BONE, METIS resembles watershed and needs nearly the same number of iterations, whereas Cartesian needs 1.6 to 1.8 times as many. $\mathrm{T_{tot}}$ largely follows the same trend. Another observation is that the GMRES iterations grow with loading at similar rates, regardless of the decomposition (i.e., by a factor of 1.5 to 2.1 in hyperelasticity and 1.1 to 1.7 in elastoplasticity). Therefore, the decomposition does seem to affect the efficacy of $\mathrm{M_G}$, but not how fast $\mathrm{M_G}$ degrades with loading. With hPLMM, the dependence on decomposition is expected to be weaker~\cite{khan2025hPLMM}. This is because hPLMM captures how the displacement field varies along each subdomain interface, whereas PLMM assumes the displacement to be uniform.

\newpage

\section*{References}
\bibliographystyle{unsrtnat}
\bibliography{./References.bib}

\end{document}